\documentclass[11pt]{article}
\usepackage[a4paper,margin=1.45in]{geometry}
\usepackage{amsmath}
\numberwithin{equation}{section}
\usepackage{amssymb}
\usepackage{amsthm}
\usepackage{txfonts,xcolor}
\usepackage[english]{babel}
\usepackage{titlesec}
\usepackage{hyperref}
\hypersetup{
    colorlinks=true,
    linkcolor=blue,   
    citecolor=blue,   
    urlcolor=blue,    
    filecolor=blue    
}

\newtheorem{thm}{Theorem}[section]
\newtheorem{cor}[thm]{Corollary}
\newtheorem{lem}[thm]{Lemma}
\newtheorem{prop}[thm]{Proposition}
\newtheorem{ques}[thm]{Question}

\theoremstyle{definition}
\newtheorem{rem}[thm]{Remark}
\newtheorem{exmpl}[thm]{Example}
\newtheorem{defn}[thm]{Definition}

\def\tr{{\operatorname{Tr}}}
\def\norm{{\operatorname{Norm}}}

\newcommand{\vect}[1]{\mathbf{#1}}
\newcommand{\CD}{\operatorname{CD}}

\titleformat{\section}{\normalfont\normalsize\bfseries}{\thesection.}{0.5em}{}
\titleformat{\subsection}{\normalfont\normalsize\itshape}{\thesubsection.}{0.5em}{}
\titlespacing*{\section}{0pt}{2.5ex plus 1ex minus .2ex}{1.2ex plus .2ex}
\titlespacing*{\subsection}{0pt}{2ex plus 1ex minus .2ex}{1ex plus .2ex}
\hypersetup{pdftitle={Hidden eigenvalues of matrices over the quaternions and other Cayley--Dickson algebras},pdfauthor={Elisheva Shezifi, Solomon Vishkautsan}}

\begin{document}

\begin{center}
{\Large Hidden eigenvalues of matrices over the quaternions and other Cayley--Dickson algebras\par}
\vspace{1.5em}
{\large Elisheva Shezifi\textsuperscript{a}, Solomon Vishkautsan\textsuperscript{b}\par}
\vspace{1em}
{\footnotesize\itshape \textsuperscript{a}Michlalah Jerusalem College, Barukh Duvdevani St.\ 36, Jerusalem, 9116002, Israel\\
\textsuperscript{b}Department of Computer Science, Tel-Hai University of Kiryat Shmona in the Galilee, Upper Galilee, 12208, Israel\par}
\end{center}
{\renewcommand{\thefootnote}{}\footnotetext{\emph{Email addresses:} \href{mailto:mshezifi@gmail.com}{mshezifi@gmail.com} (Elisheva Shezifi), \href{mailto:wishcow@gmail.com}{wishcow@gmail.com} (Solomon Vishkautsan)}}

\vspace{1em}
\noindent\rule{\textwidth}{0.4pt}

\noindent\textbf{Abstract}

\smallskip
\noindent Extending the base field of a matrix may produce new eigenvalues outside the field, but never inside it. For an algebra $A$ this fails: an element of $A$ can be a left or right eigenvalue of $M \in \mathrm{M}_n(A)$ over a larger algebra without being one over $A$; we call such an eigenvalue \emph{hidden}. Motivated by quaternionic matrices over the octonions, we study hidden eigenvalues for the Cayley--Dickson double $\mathrm{CD}(A) = A \oplus A\ell$ of a unital $F$-algebra $A$ with involution. We show that every eigenvector belonging to a hidden eigenvalue lies in $A^n\ell$, and characterize these eigenvalues via the left spectrum of the entrywise conjugate $\overline{M}$. When $A$ is a Cayley--Dickson algebra or an associative division algebra, hidden eigenvalues can instead be described via the left spectrum of $M^t$. As an application, over any such $A$, a matrix over $F$ has no hidden eigenvalues and its left and right spectra coincide, extending a theorem of Zhang. For the quaternions $A = \mathbb{H}$ and octonions $\mathrm{CD}(A) = \mathbb{O}$, these characterizations completely describe the $2 \times 2$ case and show that the octonionic right spectrum need not be a union of similarity classes. We also give a unified treatment of the hidden eigenvalues of Hermitian matrices $M \in \mathrm{M}_n(\mathbb{H})$ and a direct proof that $M$ is positive definite over $\mathbb{O}$ if and only if $M$ and $M^t$ are positive definite over $\mathbb{H}$. \vspace{10pt} 

\vspace{-0.5ex}
\noindent\rule{\textwidth}{0.4pt}
\vspace{1ex}

\section{Introduction}\label{sec:intro}

Eigenvalues of an $n\times n$ matrix $M$ over a field $F$ have a property so basic that it is rarely stated: they do not depend on where one looks for eigenvectors. If $K\supseteq F$ is a field extension and $\lambda\in F$ satisfies $M\vect{v}=\lambda\vect{v}$ for some nonzero $\vect{v}\in K^n$, then $\det(M-\lambda I)=0$, so $\lambda$ already has an eigenvector in $F^n$. In other words, extending the field may produce new eigenvalues outside $F$, but never new eigenvalues inside $F$. In this paper we study how this principle fails for matrices over noncommutative and nonassociative algebras, and in particular for quaternionic matrices regarded as octonionic matrices.

The following example, from \cite[Example~3.8]{ChapmanVishkautsan:2025a}, shows the failure in its simplest form. Let $\mathbb{H}$ be Hamilton's real quaternions and $\mathbb{O}=\mathbb{H}\oplus\mathbb{H}\ell$ Cayley's real octonions, with product \eqref{eq:cd-mult-rule} below (where $\gamma=-1$). For the matrix
\begin{equation}\label{eq:intro-example}
M = \begin{pmatrix} i & 1 \\ ij & j\end{pmatrix}\in \mathrm{M}_2(\mathbb{H}),
\end{equation}
there is no nonzero $\vect{v}\in\mathbb{H}^2$ with $M\vect{v}=0$, but $M\vect{v}=0$ for $\vect{v}=(\ell,-i\ell)^t\in\mathbb{O}^2$. Thus $0$ is an eigenvalue of $M$ over $\mathbb{O}$ but not over $\mathbb{H}$. We call such an eigenvalue \emph{hidden}: it lies in $\mathbb{H}$, but all of its eigenvectors lie outside $\mathbb{H}^2$. This is different from the octonionic eigenvalues outside $\mathbb{H}$ that a quaternionic matrix may acquire, as in \cite[(22)]{DrayManogue:1998}: here the eigenvalue itself is quaternionic.

In this example the eigenvalue $0$ is central, so it does not matter on which side it multiplies. In general, when $A$ is a noncommutative algebra, the notion of an eigenvalue of a matrix $M\in \mathrm{M}_n(A)$ splits in two: $\lambda\in A$ is a \emph{left eigenvalue} of $M$ if $M\vect{v}=\lambda\vect{v}$ for some nonzero $\vect{v}\in A^n$, and a \emph{right eigenvalue} if $M\vect{v}=\vect{v}\lambda$; in either case $\vect{v}$ is an \emph{eigenvector} associated with $\lambda$. The classical properties of eigenvalues are divided between the two notions: $\lambda$ is a left eigenvalue exactly when left multiplication by $M-\lambda I$ is not injective on $A^n$, whereas, for associative $A$, right eigenvalues are the ones compatible with similarity and diagonalization.

The best understood noncommutative case is that of the quaternions. Quaternionic matrices are well behaved with respect to right eigenvalues: the right spectrum of $M\in \mathrm{M}_n(\mathbb{H})$ consists of $n$ similarity classes $\{q\lambda q^{-1}:0\neq q\in\mathbb{H}\}$\footnote{The element $q\lambda q^{-1}$ is also called a \emph{conjugate} of $\lambda$, and similarity classes are also called \emph{conjugacy classes}, for instance in \cite[Section~8.2]{Cohn:1995} and \cite{Chapman:2020a}. We reserve the word ``conjugate'' for the involution $x\mapsto\overline{x}$.}, counted with multiplicity \cite{Brenner:1951,Lee:1949} (see also \cite[Theorem~5.4]{Zhang:1997}). Left eigenvalues are much harder to handle. Wood proved that every quaternionic matrix has a left eigenvalue \cite{Wood:1985}, but the left spectrum is not invariant under similarity, and it is known explicitly only for $2\times2$ matrices \cite{HuangSo:2001}, with partial results for $3\times3$ matrices \cite{So:2005,MaciasVirgosPereiraSaez:2013}. Over the octonions, the lack of associativity adds a further difficulty, and the eigenvalue problem has mostly been studied for Hermitian matrices, starting with Ogievetski\u{\i} \cite{Ogievetskii:1981} and continuing with the work of Dray, Manogue and their coauthors \cite{DrayManogue:1998,DrayJaneskyManogue:2000a,DrayManogueOkubo:2002,GillowWilesDray:2010}, Okubo \cite{Okubo:1999}, Tian \cite{Tian:2000} and Rodman \cite{Rodman:2014}. For $2\times2$ octonionic matrices both spectra are nonempty, and the left spectrum can be computed explicitly \cite{ChapmanVishkautsan:2025a,ChapmanLevinVishkautsan:2027}. Beyond these special classes there is no general description of the left or right spectrum of an octonionic matrix.

Real hidden eigenvalues have in fact appeared, without a name, in the work of Dray and Manogue \cite{DrayManogue:1998} and of Dray, Manogue and Okubo \cite{DrayManogueOkubo:2002}, who showed that a Hermitian quaternionic matrix regarded over $\mathbb{O}$ can acquire a second family of real eigenvalues with octonionic eigenvectors; we recover this in Theorem~\ref{thm:dmo} and Proposition~\ref{prop:herm-general}. A related notion is that of local eigenvalues, introduced by Flaut and Nechifor \cite[Definition~2.7]{FlautNechifor:2023}: for a matrix over an associative subalgebra $A$ of a Cayley--Dickson division algebra $B$, these are its left and right eigenvalues with eigenvectors in $A^n$. In this language, hidden eigenvalues are the eigenvalues in $A$ that are not local.

The matrix in \eqref{eq:intro-example} leads us to study hidden eigenvalues in the generality of the Cayley--Dickson doubling process, which we briefly recall now (see \cite[Chapter~III, Section~4]{Schafer:1966}). Throughout this paper, let $A$ be a unital (though not necessarily commutative or associative) algebra over a field $F$, equipped with an involution $x\mapsto\overline{x}$, that is, an $F$-linear anti-automorphism of $A$ whose square is the identity. When $A$ is commutative this includes the identity map; in particular, $A=F$ with the trivial involution is allowed. For a choice of scalar $\gamma \in F^\times$, the Cayley--Dickson doubling process produces the algebra $\CD(A)=A\{\gamma\}$, defined as the direct sum $A\oplus A\ell$ with the product
\begin{equation} \label{eq:cd-mult-rule}
(q+r\ell)(s+t\ell)=qs+\gamma \overline{t}r+(tq+r\overline{s})\ell
\end{equation}
for all $q,r,s,t \in A$. In particular $\ell^2 = \gamma$, and the involution extends to $\CD(A)$ by $\overline{q+r\ell}=\overline{q}-r\ell$. 

Iterating the doubling process 
starting from a quadratic \'etale $F$-algebra (or from $F$ itself when $\operatorname{char} F \neq 2$) yields the Cayley--Dickson algebras. In particular, taking $F=\mathbb{R}$ and $\gamma=-1$ at each step recovers $\mathbb{C}$, $\mathbb{H}$ and $\mathbb{O}$, while over an arbitrary field the construction produces all quaternion and octonion algebras (including split cases). We recall what we need about them in Section~\ref{sec:cd}.

\begin{defn}\label{def:hidden}
Let $M\in \mathrm{M}_n(A)$. An element $\lambda\in A$ is a \emph{hidden left} (resp.\ \emph{right}) \emph{eigenvalue} of $M$ if it is a left (resp.\ right) eigenvalue of $M$ regarded as a matrix over $\CD(A)$, that is, $M\vect{v}=\lambda\vect{v}$ (resp.\ $M\vect{v}=\vect{v}\lambda$) for some nonzero $\vect{v}\in \CD(A)^n$, but it is not a left (resp.\ right) eigenvalue of $M$ over $A$.
\end{defn}

We now describe the main results of this paper.
\begin{itemize}
\item Section~\ref{rlhe}: The eigenvectors belonging to a hidden left or right eigenvalue all lie in $A^n\ell$, and the hidden eigenvalues of $M$ are determined by the left spectrum of the entrywise conjugate $\overline{M}$ (Corollary~\ref{cor:hidden-char}) and, when $A$ is an associative division algebra or a Cayley--Dickson algebra, by that of $M^t$ (Corollary~\ref{cor:hidden-char-transpose}). When $A$ is commutative there are no hidden left eigenvalues, and none at all if the involution is trivial (Corollary~\ref{cor:commutative} and Example~\ref{ex:commutative}), but for $A=\mathbb{C}$ with complex conjugation hidden right eigenvalues occur (Example~\ref{ex:commutative}). If $A$ is a Cayley--Dickson algebra or an associative division algebra, a matrix with entries in $F$ has no hidden eigenvalues, and its left and right spectra over $A$ coincide (Corollary~\ref{cor:real}). For $A=\mathbb{H}$, the latter is a theorem of Zhang \cite[Theorem~5.2]{Zhang:1997}; our proof extends it to every Cayley--Dickson algebra---such as $\mathbb{O}$, the split octonions and the sedenions $\mathbb{O}\{-1\}$---even in the presence of zero divisors.
\item Section~\ref{sec:2x2}: For $M=\left(\begin{smallmatrix}a&b\\ c&d\end{smallmatrix}\right)$ over any Cayley--Dickson algebra or associative division algebra, with left spectrum $\sigma_L(M)$, the hidden left eigenvalues of $M$ are the elements $a+d-\mu\notin\sigma_L(M)$ with $\mu\in\sigma_L(M)$, and the hidden right eigenvalues have a similar description (Corollary~\ref{cor:2x2-general}). For $M\in\mathrm{M}_2(\mathbb{H})$, whose left spectrum was computed by Huang and So \cite{HuangSo:2001}, this gives an explicit description of all hidden eigenvalues: there are at most two hidden left eigenvalues; there are at most two hidden right eigenvalues if $\sigma_L(M)$ is finite, and, if $\sigma_L(M)$ is infinite, none if $M$ is real and infinitely many otherwise (Theorem~\ref{thm:2x2-hidden}).
\item Section~\ref{sec:right-spectrum-conj}: We use hidden right eigenvalues to show that, unlike over $\mathbb{H}$, the right spectrum of an octonionic matrix need not be a union of similarity classes, already for a $2\times2$ quaternionic matrix (Example~\ref{ex:hidden-eigenvalues}).
\item Section~\ref{sec:hermitian}: For Hermitian quaternionic matrices regarded over $\mathbb{O}$, we place the results of Dray, Manogue and others in the framework of hidden eigenvalues, and obtain a description of the non-real hidden right eigenvalues and a direct proof of the criterion for positive definiteness over $\mathbb{O}$. We also show that, although $2\times2$ Hermitian matrices have no hidden left eigenvalues (Proposition~\ref{prop:herm2}), a $3\times3$ Hermitian matrix can have a non-real one (Example~\ref{ex:herm3-left}).
\end{itemize}

\section{Cayley--Dickson algebras}\label{sec:cd}

In this section we recall the facts about Cayley--Dickson algebras that are used in the rest of the paper. We keep the notation of the introduction: $A$ is a unital $F$-algebra with involution $x\mapsto\overline{x}$, and $\CD(A)=A\{\gamma\}=A\oplus A\ell$ with the product \eqref{eq:cd-mult-rule}. The following well-known identities follow directly from \eqref{eq:cd-mult-rule}: for all $p,q\in A$,
\begin{align}
\ell q&=\overline{q}\ell,\label{eq:cd-lq}\\
p(q\ell)&=(qp)\ell,\label{eq:cd-pql}\\
(p\ell)q&=(p\overline{q})\ell.\label{eq:cd-plq}
\end{align}
Moreover, $x_1+x_2\ell = y_1+y_2\ell$ if and only if $x_1=y_1$ and $x_2=y_2$, for any $x_1,x_2,y_1,y_2\in A$. (When $\operatorname{char}F=2$, $\CD(F)\cong F[x]/(x^2-\gamma)$ is never \'etale, which is why the general definition below starts from a quadratic \'etale algebra.)

A Cayley--Dickson algebra is obtained by iterating the doubling process a finite number of times, starting with a quadratic \'etale $F$-algebra $K$ (that is, either a quadratic separable field extension of $F$ or the split algebra $F \times F$), equipped with its unique nontrivial $F$-algebra automorphism of order $2$. When $\operatorname{char}F\neq2$, $\CD(F)=F\{\gamma\}$ with the trivial involution on $F$ is such an algebra $K$, so starting the iteration from $F$ itself, as in the introduction, gives the same algebras from dimension $2$ on; $F$ itself is not counted as a Cayley--Dickson algebra. Cayley--Dickson algebras (regardless of the characteristic of $F$) are endowed with a linear trace $\tr(q)=q+\overline{q}\in F$ and a quadratic norm $\norm(q)=q\overline{q}\in F$, which satisfy $q^2-\tr(q)q+\norm(q)=0$ for all $q\in A$.

When $\dim A=4$, $A$ is called a quaternion $F$-algebra, and when $\dim A=8$, an octonion algebra. Over $\mathbb{R}$, choosing $\gamma=-1$ at each step gives $\mathbb{C}$, $\mathbb{H}$ and $\mathbb{O}$, while $\mathbb{H}\{1\}$ is the algebra of split octonions. Quaternion algebras are associative; octonion algebras are not associative, but they are alternative, and in particular flexible, that is, $(xy)x=x(yx)$ for all $x,y$ \cite[Theorem~1.6.2 and Lemma~1.4.2]{SpringerVeldkamp:2000}.

For $q$ in $\mathbb{C}$, $\mathbb{H}$ or $\mathbb{O}$ we write $\operatorname{Re}q=\tfrac12(q+\overline{q})\in\mathbb{R}$ and $\operatorname{Im}q=\tfrac12(q-\overline{q})$, so that $q=\operatorname{Re}q+\operatorname{Im}q$ (for $\mathbb{C}$, $\operatorname{Im}q$ is thus the pure element $q-\operatorname{Re}q$, not a real number). We call $q$ \emph{pure} if $\operatorname{Re}q=0$, and write $\operatorname{Im}A$ for the space of pure elements of $A$. Finally, $|q|=\sqrt{q\overline{q}}$, and $\langle x,y\rangle=\operatorname{Re}(x\overline{y})$ is the associated real inner product, so that $\langle q,q\rangle=|q|^2$.

\section{Hidden left and right eigenvalues} \label{rlhe}

Throughout this section, $A$ is an $F$-algebra with involution as in the introduction, and $\CD(A)=A\oplus A\ell$ with the product \eqref{eq:cd-mult-rule}. Thus the involution is $F$-linear, satisfies $\overline{\overline{x}}=x$, and is order-reversing, i.e., $\overline{xy}=\overline{y}\,\overline{x}$ for all $x,y\in A$.

The following lemma generalizes Lemma 5.1 in \cite{ChapmanVishkautsan:2025b}.

\begin{lem} \label{lem:Avl}
        Let $M\in \mathrm{M}_n(A)$ and $\vect{v}\in{A}^n$. Then
        \begin{equation}\label{eq:Avl}
        M(\vect{v}\ell)=(\vect{v}^tM^t)^t\ell= \overline{\left(\overline{M}\,\overline{\vect{v}}\right)}\ell.
        \end{equation}
\end{lem}

\begin{proof}
    Let $M=(a_{ij})$ and $\vect{v}=(v_1,\ldots,v_n)^t.$
    Using \eqref{eq:cd-pql} and the fact that the involution is order-reversing, we have that the $i$-th entry of $M(\vect{v}\ell)$ is
    \[\sum_{j=1}^na_{ij}(v_j\ell)=\sum_{j=1}^n(v_ja_{ij})\ell=\overline{\left(\sum_{j=1}^n\overline{a}_{ij}\overline{v}_j\right)} \ell,\]
    which is the $i$-th entry of $(\vect{v}^tM^t)^t\ell$ and of $\overline{\left(\overline{M}\,\overline{\vect{v}}\right)}\ell$.
\end{proof}

In other words, by \eqref{eq:cd-pql}, $A$ acts on $A\ell$ through the opposite algebra
$A^{\mathrm{op}}$ (the same underlying $F$-vector space with product $a\cdot_{\mathrm{op}}b=ba$), and the first equality in \eqref{eq:Avl} says that $M$ acts on $A^n\ell\cong(A^{\mathrm{op}})^n$ as a
matrix over $A^{\mathrm{op}}$.

For $A=\mathbb{H}$ and Hermitian $M$, Lemma~\ref{lem:Avl} is the identity $M(\ell\vect{v})=\ell(\overline{M}\vect{v})$ used by Dray and Manogue \cite[Section~6]{DrayManogue:1998} and by Dray, Manogue and Okubo \cite[(14)]{DrayManogueOkubo:2002} (note that $\ell\vect{v}=\overline{\vect{v}}\ell$ by \eqref{eq:cd-lq}).

\begin{prop}\label{prop:cd-eigen-split}
Let $M\in \mathrm{M}_n(A)$, $\lambda\in A$ and $\vect{u},\vect{v}\in A^n$. Then
\begin{enumerate}
    \item $M(\vect{u}+\vect{v}\ell)=\lambda(\vect{u}+\vect{v}\ell)$ if and only if
    $M\vect{u}=\lambda\vect{u}$ and $\overline{M}\,\overline{\vect{v}}=\overline{\lambda}\,\overline{\vect{v}}$;
    \item $M(\vect{u}+\vect{v}\ell)=(\vect{u}+\vect{v}\ell)\lambda$ if and only if
    $M\vect{u}=\vect{u}\lambda$ and $\overline{M}\,\overline{\vect{v}}=\lambda\,\overline{\vect{v}}$.
\end{enumerate}
\end{prop}

\begin{proof}
By Lemma~\ref{lem:Avl}, $M(\vect{u}+\vect{v}\ell)=M\vect{u}+\overline{(\overline{M}\,\overline{\vect{v}})}\,\ell$.
By \eqref{eq:cd-pql} and \eqref{eq:cd-plq}, $\lambda(\vect{u}+\vect{v}\ell)=\lambda\vect{u}+(\vect{v}\lambda)\ell$ and
$(\vect{u}+\vect{v}\ell)\lambda=\vect{u}\lambda+(\vect{v}\,\overline{\lambda})\ell$, where products of a vector
and an element of $A$ are taken entrywise. Comparing the $A$-components and the $\ell$-components,
the left eigenvalue equation holds if and only if $M\vect{u}=\lambda\vect{u}$ and
$\overline{(\overline{M}\,\overline{\vect{v}})}=\vect{v}\lambda$, and the right eigenvalue equation holds
if and only if $M\vect{u}=\vect{u}\lambda$ and $\overline{(\overline{M}\,\overline{\vect{v}})}=\vect{v}\,\overline{\lambda}$.
Since the involution is order-reversing, conjugating the second equation of each pair gives
$\overline{M}\,\overline{\vect{v}}=\overline{\lambda}\,\overline{\vect{v}}$ and
$\overline{M}\,\overline{\vect{v}}=\lambda\,\overline{\vect{v}}$, respectively.
\end{proof}

Proposition~\ref{prop:cd-eigen-split} also describes the whole eigenspace of $\lambda\in A$ over $\CD(A)$.

\begin{cor}\label{cor:eigenspace-split}
Let $M\in \mathrm{M}_n(A)$ and $\lambda\in A$. The set of $\vect{x}\in \CD(A)^n$ with $M\vect{x}=\lambda\vect{x}$
is an $F$-vector space, equal to the direct sum of
\[\{\vect{u}\in A^n : M\vect{u}=\lambda\vect{u}\}\quad\text{and}\quad
\{\vect{v}\ell : \vect{v}\in A^n,\ \overline{M}\,\overline{\vect{v}}=\overline{\lambda}\,\overline{\vect{v}}\}.\]
Similarly, the set of $\vect{x}\in \CD(A)^n$ with $M\vect{x}=\vect{x}\lambda$ is the direct sum of
\[\{\vect{u}\in A^n : M\vect{u}=\vect{u}\lambda\}\quad\text{and}\quad
\{\vect{v}\ell : \vect{v}\in A^n,\ \overline{M}\,\overline{\vect{v}}=\lambda\,\overline{\vect{v}}\}.\]
In particular, if $\vect{u}\in A^n$ and $\vect{v}\ell$ are eigenvectors of $M$ for the same left
(resp.\ right) eigenvalue $\lambda$, then $\alpha\vect{u}+\beta\vect{v}\ell$ is again an eigenvector
for $\lambda$ for every $(\alpha,\beta)\in F^2\setminus\{(0,0)\}$.
\end{cor}

\begin{proof}
The conditions in Proposition~\ref{prop:cd-eigen-split} are $F$-linear in $\vect{u}$ and $\vect{v}$
(the involution is $F$-linear), and each involves only one of them, so the solution set is the sum
of the two $F$-subspaces above. The sum is direct because $\vect{u}+\vect{v}\ell=0$ forces
$\vect{u}=\vect{v}=0$. For the last statement, $\alpha\vect{u}+\beta\vect{v}\ell=(\alpha\vect{u})+(\beta\vect{v})\ell$
lies in this space, and it is nonzero because $\vect{u}\neq0$, $\vect{v}\neq0$ and $(\alpha,\beta)\neq(0,0)$.
\end{proof}

\begin{cor}\label{cor:u-part-is-zero}
Let $M\in \mathrm{M}_n(A)$ and let $\vect{u}+\vect{v}\ell \in \CD(A)^n$ be an eigenvector of $M$ for a hidden left (resp.\ right)
eigenvalue $\lambda \in A$. Then $\vect{u}=0$.
\end{cor}

   \begin{proof}
   The $A$-component $\vect{u}$ lies in the first direct summand of Corollary~\ref{cor:eigenspace-split},
   which is zero because $\lambda$ is not a left (resp.\ right) eigenvalue of $M$ over $A$.
   \end{proof}
   
\begin{cor}\label{cor:vl-eigvec}
Let $M\in \mathrm{M}_n(A)$, $\lambda\in A$ and $0\neq\vect{v}\in A^n$. Then $\vect{v}\ell$ is an
eigenvector of $M$ for the left (resp.\ right) eigenvalue $\lambda$ if and only if
$\overline{\vect{v}}$ is an eigenvector of $\overline{M}$ for the left eigenvalue
$\overline{\lambda}$ (resp.\ $\lambda$).
\end{cor}

\begin{proof}
This is Proposition~\ref{prop:cd-eigen-split} with $\vect{u}=0$.
\end{proof}

\begin{cor}\label{cor:hidden-char}
Let $M\in \mathrm{M}_n(A)$ and $\lambda\in A$.
\begin{enumerate}
    \item $\lambda$ is a hidden left eigenvalue of $M$ if and only if $\overline{\lambda}$ is a
    left eigenvalue of $\overline{M}$ and $\lambda$ is not a left eigenvalue of $M$.
    \item $\lambda$ is a hidden right eigenvalue of $M$ if and only if $\lambda$ is a
    left eigenvalue of $\overline{M}$ and $\lambda$ is not a right eigenvalue of $M$.
\end{enumerate}
\end{cor}

\begin{proof}
If $\lambda$ is a hidden left (resp.\ right) eigenvalue of $M$, then it is not a left (resp.\ right)
eigenvalue of $M$ over $A$, and by Corollary~\ref{cor:u-part-is-zero} it has an eigenvector $\vect{v}\ell$
with $\vect{v}\neq0$. By Corollary~\ref{cor:vl-eigvec}, $\overline{\lambda}$ (resp.\ $\lambda$) is then a
left eigenvalue of $\overline{M}$. Conversely, if $\overline{M}\,\overline{\vect{v}}=\overline{\lambda}\,\overline{\vect{v}}$
(resp.\ $\overline{M}\,\overline{\vect{v}}=\lambda\,\overline{\vect{v}}$) with $\vect{v}\neq0$, then
$\vect{v}\ell$ is an eigenvector of $M$ for $\lambda$ by Corollary~\ref{cor:vl-eigvec}, so $\lambda$ is a
left (resp.\ right) eigenvalue of $M$ over $\CD(A)$; it is hidden exactly when it is not one over $A$.
\end{proof}

For many algebras, including every Cayley--Dickson algebra and every associative division algebra, the condition on $\overline{M}$ in
Corollary~\ref{cor:hidden-char} can be replaced by a condition on the transpose $M^t$.
Recall that a bilinear form $B\colon A\times A\to F$ is \emph{associative} (or \emph{invariant}) if $B(ab,c)=B(a,bc)$ for all
$a,b,c\in A$ (cf.\ \cite[Section~32]{KnusEtAl:1998}). For instance, if $A$ is a Cayley--Dickson algebra, then
$B(x,y)=\tr(xy)$ is a nondegenerate associative bilinear form; see \cite[Lemma~2 and Theorem~1]{Schafer:1954}
for associativity and \cite[p.~440]{Schafer:1954} for nondegeneracy when $\operatorname{char}F\neq2$. In every
characteristic, symmetry, associativity and nondegeneracy pass from $A$ to $\CD(A)$ by induction on the number
of doublings, starting from the trace form of the quadratic \'etale algebra $K$, since
$\tr(\overline{x})=\tr(x)$ and $\tr\big((q+r\ell)(s+t\ell)\big)=\tr(qs)+\gamma\tr(\overline{t}r)$.
The following proposition generalizes a result of Ahmad and Ali for $A=\mathbb{H}$
\cite[Lemma~3.1]{AhmadAli:2018}.

\begin{prop}\label{prop:transpose}
Let $A$ be a finite-dimensional unital $F$-algebra with an $F$-linear order-reversing involution
$x\mapsto\overline{x}$, and suppose that $A$ admits a nondegenerate associative bilinear form
$B\colon A\times A\to F$. Then for every $M\in \mathrm{M}_n(A)$ and $\mu\in A$,
the $F$-vector spaces $\{\vect{u}\in A^n : \overline{M}\vect{u}=\overline{\mu}\vect{u}\}$ and
$\{\vect{v}\in A^n : M^t\vect{v}=\mu\vect{v}\}$ have the same dimension. In particular, $\overline{\mu}$ is a left eigenvalue of $\overline{M}$ if and only if
$\mu$ is a left eigenvalue of $M^t$.
\end{prop}

\begin{proof}
Define $\langle x,y\rangle_B = B(\overline{x},y)$ on $A$. Since $x\mapsto\overline{x}$ is an
$F$-linear bijection, $\langle\,,\rangle_B$ is a nondegenerate bilinear form on $A$, and for all
$x,y,z\in A$,
\[
\langle xy,z\rangle_B = B(\overline{xy},z) = B(\overline{y}\,\overline{x},z)
= B(\overline{y},\overline{x}z) = \langle y,\overline{x}z\rangle_B.
\]
Extending $\langle\,,\rangle_B$ entrywise to the nondegenerate form
$\langle\vect{v},\vect{u}\rangle_B = \sum_{i=1}^n \langle v_i,u_i\rangle_B$ on $A^n$, and setting
$N = M^t-\mu I$ and $N^* = \overline{N}^{\,t} = \overline{M}-\overline{\mu}I$, we obtain
\[
\langle N\vect{v},\vect{u}\rangle_B
= \sum_{i,j}\langle N_{ij}v_j,u_i\rangle_B
= \sum_{i,j}\langle v_j,\overline{N_{ij}}\,u_i\rangle_B
= \langle\vect{v},N^*\vect{u}\rangle_B.
\]
Thus the $F$-linear maps $T\colon\vect{v}\mapsto N\vect{v}$ and $T^*\colon\vect{u}\mapsto N^*\vect{u}$
on the finite-dimensional space $A^n$, whose kernels are the two spaces in the statement, are adjoint
with respect to a nondegenerate bilinear form.
Hence $\ker T^*$ is the right orthogonal complement of $\operatorname{im} T$, so
$\dim_F\ker T^* = \dim_F A^n - \dim_F\operatorname{im} T = \dim_F\ker T$.
\end{proof}

\begin{rem}\label{rem:frobenius-examples}
For an associative division algebra $A$, of any dimension and with any $F$-linear
order-reversing involution, the last statement of Proposition~\ref{prop:transpose} holds:
$\overline{M}\vect{u}=\overline{\mu}\vect{u}$ translates to
$\overline{\vect{u}}^{\,t}(M^t-\mu I)=0$, and over any division ring a square matrix has a nonzero
left null vector if and only if it has a nonzero right null vector \cite[Section~1.4, p.~22]{Cohn:1995}.
Hence the equivalence in Proposition~\ref{prop:transpose} holds for every Cayley--Dickson algebra,
with $B(x,y)=\tr(xy)$, and for every associative division algebra.
\end{rem}

\begin{cor}\label{cor:hidden-char-transpose}
Suppose that $A$ is a Cayley--Dickson algebra or an associative division algebra, and let
$M\in \mathrm{M}_n(A)$ and $\lambda\in A$.
\begin{enumerate}
    \item $\lambda$ is a hidden left eigenvalue of $M$ if and only if $\lambda$ is a left eigenvalue of
    $M^t$ and not a left eigenvalue of $M$.
    \item $\lambda$ is a hidden right eigenvalue of $M$ if and only if $\overline{\lambda}$ is a left
    eigenvalue of $M^t$ and $\lambda$ is not a right eigenvalue of $M$.
\end{enumerate}
In particular, if every left eigenvalue of $M^t$ is a left eigenvalue of $M$ (for instance, if $M$ is
symmetric), then $M$ has no hidden left eigenvalues.
\end{cor}

\begin{proof}
By Proposition~\ref{prop:transpose} and Remark~\ref{rem:frobenius-examples}, for every $\mu\in A$,
$\overline{\mu}$ is a left eigenvalue of $\overline{M}$ if and only if $\mu$ is a left eigenvalue of
$M^t$. Combine this with Corollary~\ref{cor:hidden-char}, taking $\mu=\lambda$ in part~(1) and
$\mu=\overline{\lambda}$ in part~(2).
\end{proof}

If $\lambda$ is a hidden left (resp.\ right) eigenvalue of $M$, Proposition~\ref{prop:transpose}
and Remark~\ref{rem:frobenius-examples} show that $M^t$ has an eigenvector for the left eigenvalue
$\lambda$ (resp.\ $\overline{\lambda}$), but this eigenvector need not be related in any explicit way to
the eigenvector $\vect{v}\ell$ of $M$ given by Corollary~\ref{cor:vl-eigvec}.

\begin{cor}\label{cor:commutative}
Suppose that $A$ is commutative and let $M\in \mathrm{M}_n(A)$. Then $M$ has no hidden left eigenvalues, and
$\lambda\in A$ is a hidden right eigenvalue of $M$ if and only if $\overline{\lambda}$ is an
eigenvalue of $M$ over $A$ and $\lambda$ is not.
\end{cor}

\begin{proof}
Since $A$ is commutative, left and right eigenvalues of $M$ over $A$ coincide.

Suppose $\lambda\in A$ is a hidden left eigenvalue of $M$. Then by Corollary~\ref{cor:hidden-char} there exists a nonzero $\vect{v}\in A^n$ such that $\overline{M}\,\overline{\vect{v}}=\overline{\lambda}\,\overline{\vect{v}}$.
Since $A$ is commutative, the involution is an automorphism of $A$, so applying it entrywise to the equation, we obtain $M\vect{v}=\lambda{\vect{v}}$, which contradicts the assumption that $\lambda$ is a hidden left eigenvalue. 

Now suppose $\lambda\in A$ is a hidden right eigenvalue of $M$. Then by Corollary~\ref{cor:hidden-char} there exists a nonzero $\vect{v}\in A^n$ such that $\overline{M}\,\overline{\vect{v}}=\lambda\,\overline{\vect{v}}$. Applying the involution, we obtain $M\vect{v}=\overline{\lambda}{\vect{v}}$, from which the claim follows. Conversely, if $M\vect{v}=\overline{\lambda}\vect{v}$ for some nonzero
$\vect{v}\in A^n$ and $\lambda$ is not an eigenvalue of $M$, then applying the involution gives
$\overline{M}\,\overline{\vect{v}}=\lambda\,\overline{\vect{v}}$, and $\lambda$ is a hidden right
eigenvalue by Corollary~\ref{cor:hidden-char}(2).
\end{proof}

If $A$ is a field, Corollary~\ref{cor:commutative} also follows from
Corollary~\ref{cor:hidden-char-transpose}, since $M$ and $M^t$ have the same eigenvalues.

\begin{exmpl}\label{ex:commutative}
Take $A=\mathbb{C}$ with complex conjugation and $\gamma=-1$, so that $\CD(A)=\mathbb{H}$ with
$\ell=j$. For $M=(i)\in \mathrm{M}_1(\mathbb{C})$, the only eigenvalue over $\mathbb{C}$ is $i$, but
$M\ell=i\ell=\ell(-i)$ by \eqref{eq:cd-lq}, so $-i$ is a hidden right eigenvalue with eigenvector $\ell$. When $A=F$ has
the trivial involution, $\overline{\lambda}=\lambda$, so Corollary~\ref{cor:commutative} shows that
there are no hidden left or right eigenvalues at all, in accordance with the principle stated at the beginning of the introduction.
\end{exmpl}

\begin{rem}\label{rem:base-change}
The principle from the introduction does hold for scalar extensions: for any $F$-algebra $A$,
not necessarily associative, and any field extension $K\supseteq F$, $(K\otimes_FA)^n$ is a direct sum of copies of $A^n$, each preserved by
$M$ and by left and right multiplication by $\lambda\in A$. Hence an element of $A$ is a left (resp.\ right)
eigenvalue of $M$ over $K\otimes_FA$ only if it is one over $A$.

For associative $A$, the same holds for left eigenvalues over any associative extension $B\supseteq A$
that is flat as a left $A$-module: the kernel of the right
$A$-linear map $\vect{x}\mapsto M\vect{x}-\lambda\vect{x}$ on $B^n=A^n\otimes_AB$ is its kernel on $A^n$
tensored with $B$, so no new left eigenvalues in $A$ appear over $B$. If $A$ is commutative and associative,
this applies to $B=\CD(A)$, which is then associative and free as a left $A$-module, and gives another proof
that $M$ has no hidden left eigenvalues (Corollary~\ref{cor:commutative}). The map
$\vect{x}\mapsto M\vect{x}-\vect{x}\lambda$ on $B^n$ is not right $B$-linear (it is not induced from $A^n$ by $-\otimes_AB$), and indeed $\mathbb{C}\subset\mathbb{H}$
does have hidden right eigenvalues (Example~\ref{ex:commutative}).

For noncommutative $A$ the argument does not apply to $\CD(A)$, which is not associative: on $A^n\ell$ the
matrix $M$ acts over $A^{\mathrm{op}}$ (see the paragraph after Lemma~\ref{lem:Avl}). Indeed, $0$ is a hidden
left eigenvalue of the matrix in \eqref{eq:intro-example}.
\end{rem}

\begin{cor}\label{cor:real}
Let $M\in\mathrm{M}_n(F)\subseteq\mathrm{M}_n(A)$, and write $\sigma_L(M)$ and $\sigma_R(M)$ for the sets of left and right
eigenvalues of $M$ over $A$.
\begin{enumerate}
    \item The hidden left eigenvalues of $M$ are the elements of $\sigma_R(M)\setminus\sigma_L(M)$, and
    the hidden right eigenvalues of $M$ are the elements of $\sigma_L(M)\setminus\sigma_R(M)$.
    \item If $A$ is a Cayley--Dickson algebra (or, more generally, any algebra satisfying the
    hypotheses of Proposition~\ref{prop:transpose}) or an associative division algebra, then
    $\sigma_L(M)=\sigma_R(M)$, so $M$ has no hidden left or right eigenvalues.
\end{enumerate}
\end{cor}

\begin{proof}
(1) The involution is an $F$-linear anti-automorphism of $A$, so it fixes $1$ and hence $F$; thus
$\overline{M}=M$ and $\overline{M\vect{v}}=M\overline{\vect{v}}$ for $\vect{v}\in A^n$. Applying the involution
entrywise to $M\vect{v}=\lambda\vect{v}$, where $\lambda\in A$ and $0\neq\vect{v}\in A^n$, gives
$M\overline{\vect{v}}=\overline{\vect{v}}\,\overline{\lambda}$, and conversely, so
$\lambda\in\sigma_L(M)$ if and only if $\overline{\lambda}\in\sigma_R(M)$. Now (1) follows from
Corollary~\ref{cor:hidden-char}.

(2) Since $F$ is a field, $M^t=PMP^{-1}$ for some $P\in\mathrm{GL}_n(F)$. As the multiplication of $A$ is
$F$-bilinear, scalars from $F$ commute and associate with all elements of $A$; hence $M\vect{v}=\lambda\vect{v}$
if and only if $M^t(P\vect{v})=\lambda(P\vect{v})$, so $\sigma_L(M^t)=\sigma_L(M)$. Since
$\overline{M}=M$, the proof of (1), Proposition~\ref{prop:transpose} and
Remark~\ref{rem:frobenius-examples} give, for every $\lambda\in A$,
\[
\lambda\in\sigma_R(M)\iff\overline{\lambda}\in\sigma_L(M)=\sigma_L(\overline{M})\iff
\lambda\in\sigma_L(M^t)=\sigma_L(M).
\]
Hence $\sigma_L(M)=\sigma_R(M)$, and by (1), $M$ has no hidden left or right eigenvalues.
\end{proof}

For $A=\mathbb{H}$, the equality $\sigma_L(M)=\sigma_R(M)$ in Corollary~\ref{cor:real}(2) was proved by Zhang
\cite[Theorem~5.2]{Zhang:1997}; see also \cite[Proposition~2.6]{FlautNechifor:2023}.

\begin{prop}\label{prop:left-right-swap}
Let $M\in \mathrm{M}_n(A)$ and $\lambda\in A$, and let $\vect{v}\in A^n$ be nonzero. Then $\vect{v}\ell$ is an eigenvector of $M$
for the right eigenvalue $\lambda$ if and only if $\vect{v}\ell$ is an eigenvector of $M$ for the left eigenvalue
$\overline{\lambda}$. 
\end{prop}

\begin{proof}
By \eqref{eq:cd-plq} and \eqref{eq:cd-pql}, $(\vect{v}\ell)\lambda=(\vect{v}\,\overline{\lambda})\ell=\overline{\lambda}(\vect{v}\ell)$, so the two eigenvalue equations coincide.
\end{proof}

In particular, $\lambda\mapsto\overline{\lambda}$ is a one-to-one correspondence between the right
eigenvalues $\lambda\in A$ of $M$ having an eigenvector in $A^n\ell$ and the left eigenvalues having
one, and corresponding eigenvalues have the same eigenvectors in $A^n\ell$. As the following example
shows, this correspondence does not preserve hiddenness.

\begin{exmpl}\label{ex:no-transfer}
For commutative $A$, the passage from right to left always fails (Corollary~\ref{cor:commutative}): in
Example~\ref{ex:commutative}, $\ell$ is an eigenvector for the hidden right eigenvalue $-i$ and a left
eigenvector for $\overline{-i}=i$, but $i$ is already an eigenvalue over $\mathbb{C}$. The passage from
left to right can fail as well. Let
$M=\begin{pmatrix} i+j & -k\\ 1 & 0\end{pmatrix}\in \mathrm{M}_2(\mathbb{H})$. If $M\vect{u}=i\vect{u}$ with
$\vect{u}=(u_1,u_2)^t\in\mathbb{H}^2$, the second row gives $u_1=iu_2$, and the first row then gives
$\big((i+j)i-i^2\big)u_2=ku_2$, that is, $-ku_2=ku_2$. Hence $\vect{u}=0$, and $i$ is not a left
eigenvalue of $M$ over $\mathbb{H}$. Since $\overline{M}\,(-i,1)^t=-i\,(-i,1)^t$,
Corollaries~\ref{cor:hidden-char} and~\ref{cor:vl-eigvec} show that $i$ is a hidden left eigenvalue of $M$ with eigenvector
$(i\ell,\ell)^t$, and by Proposition~\ref{prop:left-right-swap} this vector is also a right eigenvector
for $-i$. However, $-i$ is not a hidden right eigenvalue, since $M\,(i-j,\,-1+k)^t=(i-j,\,-1+k)^t\,(-i)$.
\end{exmpl}

For associative $A$, rescaling eigenvectors in $A^n$ on the right is well behaved for left eigenvalues,
since $M\vect{u}=\lambda\vect{u}$ implies $M(\vect{u}q)=\lambda(\vect{u}q)$, while for right eigenvalues
it replaces the eigenvalue by a similar one: $M\vect{u}=\vect{u}\lambda$ implies
$M(\vect{u}q)=(\vect{u}q)(q^{-1}\lambda q)$ for invertible $q$. For eigenvectors of the form
$\vect{v}\ell$ the sides are reversed, and the eigenvalue is preserved in both cases.

\begin{prop}\label{prop:rescaling}
Suppose that $A$ is associative, and let $M\in \mathrm{M}_n(A)$ and $\lambda\in A$. The set of
$\vect{v}\in A^n$ such that $\vect{v}\ell$ is an eigenvector of $M$ for the left (resp.\ right) eigenvalue
$\lambda$, together with $0$, is a left $A$-submodule of $A^n$. In particular, if $\vect{v}\ell$ is such an
eigenvector and $q\in A$ satisfies $q\vect{v}\neq0$, then $(q\vect{v})\ell$ is an eigenvector of $M$ for the
same left (resp.\ right) eigenvalue $\lambda$.
\end{prop}

\begin{proof}
By Corollary~\ref{cor:vl-eigvec} (and trivially for $\vect{v}=0$), the set in question consists of the
$\vect{v}\in A^n$ with
$\overline{M}\,\overline{\vect{v}}=\overline{\lambda}\,\overline{\vect{v}}$
(resp.\ $\overline{M}\,\overline{\vect{v}}=\lambda\,\overline{\vect{v}}$). This condition is additive in
$\vect{v}$, and since $A$ is associative it is preserved by
$\overline{\vect{v}}\mapsto\overline{\vect{v}}\,\overline{q}$, that is, by $\vect{v}\mapsto q\vect{v}$.
\end{proof}

\begin{rem}\label{rem:gamma-independence}
The results of this section, and in particular the characterizations of hidden left and right eigenvalues in
Corollaries~\ref{cor:hidden-char}, \ref{cor:hidden-char-transpose}, \ref{cor:commutative} and~\ref{cor:real}, are
independent of the doubling scalar $\gamma\in F^\times$. Indeed, since $M\in \mathrm{M}_n(A)$ and
$\lambda\in A$, the equations $M(\vect{u}+\vect{v}\ell)=\lambda(\vect{u}+\vect{v}\ell)$ and
$M(\vect{u}+\vect{v}\ell)=(\vect{u}+\vect{v}\ell)\lambda$ only involve products of two elements of $A$
and products of an element of $A$ with an element of $A\ell$, and $\gamma$ enters the product
rule~\eqref{eq:cd-mult-rule} only through products of two elements of $A\ell$. Hence the hidden left
and right eigenvalues of $M$, together with their eigenvectors, are the same in $A\{\gamma\}$ for every
$\gamma\in F^\times$; by Corollary~\ref{cor:u-part-is-zero}, these eigenvectors are exactly the nonzero
vectors $\vect{v}\ell$ described in Corollary~\ref{cor:vl-eigvec}. For
instance, $M\in \mathrm{M}_n(\mathbb{H})$ has the same hidden left and right eigenvalues over $\mathbb{O}=\mathbb{H}\{-1\}$
and over the split octonions $\mathbb{H}\{1\}$; in particular, whether $\mathbb{H}\{\gamma\}$ is a
division algebra plays no role. In other words, hidden left and right eigenvalues depend only on $A$ and its
involution, through the action of $A$ on $A\ell$. By contrast, $\gamma$ does appear as soon as two
elements of $A\ell$ are multiplied, as in the form $\operatorname{Re}\big(\vect{x}^*(M\vect{x})\big)$
for $\vect{x}\in\mathbb{O}^n$ in Section~\ref{subsec:posdef}, where the computation in the proof of
Lemma~\ref{lem:herm-quadratic-form} uses $\gamma=-1$.
\end{rem}

\section{Hidden eigenvalues of \texorpdfstring{$2\times2$}{2x2} matrices}\label{sec:2x2}

We begin with an identity that holds for $2\times2$ matrices over any unital algebra. As in
Corollary~\ref{cor:real}, for $M\in\mathrm{M}_n(A)$ we write $\sigma_L(M)$ and $\sigma_R(M)$ for the left
and right spectra of $M$ over $A$ (not over $\CD(A)$).

\begin{lem}\label{lem:2x2-transpose}
Let $A$ be a unital $F$-algebra, $M=\begin{pmatrix}a&b\\ c&d\end{pmatrix}\in\mathrm{M}_2(A)$ and
$J=\begin{pmatrix}0&1\\-1&0\end{pmatrix}\in\mathrm{M}_2(F)$. Then $JM^tJ^{-1}=(a+d)I-M$. Consequently,
for every $\lambda\in A$, the map $\vect{v}\mapsto J\vect{v}$ is an $F$-linear isomorphism from
$\{\vect{v}\in A^2: M^t\vect{v}=\lambda\vect{v}\}$ onto $\{\vect{w}\in A^2: M\vect{w}=(a+d-\lambda)\vect{w}\}$;
in particular, $\sigma_L(M^t)=\{a+d-\mu:\mu\in\sigma_L(M)\}$.
\end{lem}

\begin{proof}
A direct computation gives $JM^t=\left(\begin{smallmatrix}b&d\\-a&-c\end{smallmatrix}\right)$ and
$JM^tJ^{-1}=\left(\begin{smallmatrix}d&-b\\-c&a\end{smallmatrix}\right)=(a+d)I-M$. Since the entries of $J$
lie in $F$, and scalars from $F$ commute and associate with all elements of $A$, for $\vect{v}\in A^2$ and
$\lambda\in A$ we have $J(M^t\vect{v})=(JM^tJ^{-1})(J\vect{v})$ and $J(\lambda\vect{v})=\lambda(J\vect{v})$.
As $J$ is invertible, $M^t\vect{v}=\lambda\vect{v}$ if and only if
$\big((a+d)I-M\big)(J\vect{v})=\lambda(J\vect{v})$, that is, $M(J\vect{v})=(a+d-\lambda)(J\vect{v})$.
\end{proof}

\begin{cor}\label{cor:2x2-general}
Suppose that $A$ is a Cayley--Dickson algebra or an associative division algebra, and let
$M=\begin{pmatrix}a&b\\ c&d\end{pmatrix}\in\mathrm{M}_2(A)$.
\begin{enumerate}
    \item The hidden left eigenvalues of $M$ are the elements $a+d-\mu$ with $\mu\in\sigma_L(M)$ and
    $a+d-\mu\notin\sigma_L(M)$.
    \item The hidden right eigenvalues of $M$ are the elements $\overline{a+d-\mu}$ with
    $\mu\in\sigma_L(M)$ and $\overline{a+d-\mu}\notin\sigma_R(M)$.
\end{enumerate}
\end{cor}

\begin{proof}
This follows from Corollary~\ref{cor:hidden-char-transpose} and Lemma~\ref{lem:2x2-transpose}.
\end{proof}

For instance, Corollary~\ref{cor:2x2-general} applies to $2\times2$ octonionic matrices regarded over the
sedenions $\mathbb{O}\{-1\}$, whose left spectra can be computed explicitly
\cite{ChapmanVishkautsan:2025a,ChapmanLevinVishkautsan:2027}.

In the rest of this section $A=\mathbb{H}$ and $\CD(A)=\mathbb{O}$; by
Remark~\ref{rem:gamma-independence}, nothing changes if $\mathbb{O}$ is replaced by the split octonions.
For $2\times2$ quaternionic matrices, the left spectrum was determined by Huang and So
\cite{HuangSo:2001}, and Corollary~\ref{cor:2x2-general} turns their results into an explicit
description of the hidden left and right eigenvalues. The right
spectrum $\sigma_R(M)$, which also enters Theorem~\ref{thm:2x2-hidden}(3) below, poses no difficulty: it is
the union of the similarity classes of the eigenvalues of the complex adjoint matrix of $M$
\cite[Theorem~5.4]{Zhang:1997}. 

\begin{thm}\label{thm:2x2-hidden}
Let $M=\begin{pmatrix}a&b\\ c&d\end{pmatrix}\in \mathrm{M}_2(\mathbb{H})$.
\begin{enumerate}
    \item $\sigma_L(M^t)=\{a+d-\mu:\mu\in\sigma_L(M)\}$; if $bc=0$, then
    $\sigma_L(M^t)=\sigma_L(M)=\{a,d\}$.
    \item The hidden left eigenvalues of $M$ are the elements $a+d-\mu$ with $\mu\in\sigma_L(M)$ and
    $a+d-\mu\notin\sigma_L(M)$. In particular, $M$ has no hidden left eigenvalues if $bc=0$ or if
    $\sigma_L(M)$ is infinite, and at most two hidden left eigenvalues otherwise.
    \item The hidden right eigenvalues of $M$ are the elements $\overline{a+d-\mu}$ with
    $\mu\in\sigma_L(M)$ and $\overline{a+d-\mu}\notin\sigma_R(M)$. In particular, $M$ has no hidden
    right eigenvalues if $bc=0$, at most two if $\sigma_L(M)$ is finite, and, if $\sigma_L(M)$ is
    infinite, none if $M\in\mathrm{M}_2(\mathbb{R})$ and infinitely many otherwise.
\end{enumerate}
\end{thm}

\begin{proof}
(1) The first claim is Lemma~\ref{lem:2x2-transpose}. If $bc=0$, then $\sigma_L(M)=\{a,d\}$
\cite[Theorem~2.3(a)]{HuangSo:2001}, and hence $\sigma_L(M^t)=\{a+d-a,\,a+d-d\}=\{a,d\}$.

(2) The description is Corollary~\ref{cor:2x2-general}(1). If $bc=0$, then
$\sigma_L(M^t)=\sigma_L(M)$ by (1). If $\sigma_L(M)$ is infinite, then $bc\neq0$ and, by
\cite[Theorem~3.2]{HuangSo:2001}, $\sigma_L(M)=\{\tfrac{a+d}{2}+\tfrac{b}{2}x:\ \overline{x}=-x,\
|x|^2=\delta\}$ for some real $\delta>0$; this set is invariant under $\mu\mapsto a+d-\mu$
(replace $x$ by $-x$), so again $\sigma_L(M^t)=\sigma_L(M)$. If $\sigma_L(M)$ is finite, it has at most
two elements \cite[Theorem~3.1]{HuangSo:2001}, and hence so does $\sigma_L(M^t)$.

(3) By Corollary~\ref{cor:hidden-char-transpose}(2), $\lambda$ is a hidden right eigenvalue if and only
if $\overline{\lambda}\in\sigma_L(M^t)$ and $\lambda\notin\sigma_R(M)$, with the former described in (1). If $bc=0$, then $\overline{\lambda}\in\{a,d\}$, so $\lambda$ is $\overline{a}$ or
$\overline{d}$, which are similar to $a$ and $d$ respectively. Since the right spectrum of a triangular
quaternionic matrix is the union of the similarity classes of its diagonal entries
\cite[Section~2]{HuangSo:2001}, $\lambda\in\sigma_R(M)$, so $\lambda$ is not a hidden right eigenvalue.
If $\sigma_L(M)$ is finite, it has at most two elements, and so $M$ has at most two hidden right
eigenvalues.

Finally, suppose that $S=\sigma_L(M)$ is infinite. As in the proof of (2),
$\sigma_L(M^t)=a+d-S=S$, so $\lambda$ is a hidden right eigenvalue if and only if $\lambda=\overline{\nu}$
for some $\nu\in S$ with $\overline{\nu}\notin\sigma_R(M)$. Since every quaternion is similar to its
conjugate, $\overline{\nu}\in\sigma_R(M)$ if and only if $\nu\in\sigma_R(M)$, so the hidden right
eigenvalues of $M$ are the elements $\overline{\nu}$ with $\nu\in S\setminus\sigma_R(M)$. If
$M\in\mathrm{M}_2(\mathbb{R})$, there are none by Corollary~\ref{cor:real}(2). Otherwise, by
\cite[Theorems~3.5 and~3.6 and Corollary~3.7]{HuangSo:2001}, $S$ has infinitely many distinct real parts
or infinitely many distinct moduli. Since $\sigma_R(M)$ is the union of at most two similarity classes
\cite[Theorem~5.4]{Zhang:1997}, and all elements of a similarity class have the same real part and the
same modulus, the elements of $S\cap\sigma_R(M)$ have at most two real parts and at most two moduli.
Hence $S\setminus\sigma_R(M)$ is infinite.
\end{proof}

For instance, for the matrix $M$ in \eqref{eq:intro-example}, $\mu=i+j$ is a left eigenvalue of $M$, with eigenvector $(-j,1)^t$. Since $0$ is not
a left eigenvalue of $M$, Theorem~\ref{thm:2x2-hidden}(2) shows that $0=a+d-(i+j)$ is a hidden left
eigenvalue, as observed in the introduction.

To illustrate the last case of Theorem~\ref{thm:2x2-hidden}(3): for the real matrix
$M=\left(\begin{smallmatrix}0&1\\-1&0\end{smallmatrix}\right)$, $\sigma_L(M)=\sigma_R(M)$
is the similarity class of $i$, while the matrices in Proposition~\ref{prop:herm2}(2) are not real and
have infinitely many hidden right eigenvalues.

\section{Similarity and the right spectrum over the real octonions}\label{sec:right-spectrum-conj}

Let $\mathbb{O}=\CD(\mathbb{H})$ be the real octonion algebra, obtained from $\mathbb{H}$ with
$\gamma=-1$, so that $\mathbb{O}$ is generated by $i$, $j$ and $\ell$. For $M\in \mathrm{M}_n(\mathbb{H})$, the right spectrum of $M$ is a union of similarity classes
\cite{Lee:1949}, \cite[Theorem~10]{Brenner:1951}; see also \cite[Section~8.2]{Cohn:1995} for matrices over arbitrary division rings.
Indeed, if $M\vect{u}=\vect{u}\lambda$, then $M(\vect{u}q)=(\vect{u}q)(q^{-1}\lambda q)$ for every nonzero
$q\in\mathbb{H}$. The same holds for
companion matrices over octonion division algebras \cite[Corollary~5.5]{Chapman:2020a}, and for
triangular matrices over octonion division algebras \cite[Proposition~6.1]{ChapmanLevinVishkautsan:2027}. A natural
question is whether it holds for octonionic matrices in general.

\begin{ques}\label{ques:right-spectrum-conjugation}
Let $M\in \mathrm{M}_n(\mathbb{O})$, and let $\lambda\in\mathbb{O}$ be a right eigenvalue of $M$. Is
$q\lambda q^{-1}$ also a right eigenvalue of $M$ for every nonzero $q\in\mathbb{O}$? (Here
$q\lambda q^{-1}$ is well defined since $\mathbb{O}$ is alternative.)
\end{ques}

The following example shows that the answer to this question is negative, already for a matrix $M\in \mathrm{M}_2(\mathbb{H})$
and $\lambda,q\in\mathbb{H}$.

\begin{exmpl}\label{ex:hidden-eigenvalues}
Let $M=\begin{pmatrix}0&i\\ j&0\end{pmatrix}\in \mathrm{M}_2(\mathbb{H})$. Its spectra over $\mathbb{H}$ are
stated in \cite[Example~5.2]{Zhang:1997}. We include the computation and extend it to the
hidden right eigenvalues, whose eigenvectors are in $\mathbb{O}^2$.

Let $\vect{v}=(v_1,v_2)^t\in\mathbb{H}^2$ be an eigenvector associated with either a left or a right
eigenvalue. If $v_1=0$, the first row of either eigenvalue equation gives $iv_2=0$, so every
eigenvector has $v_1\neq0$. Replacing $\vect{v}$ by $\vect{v}v_1^{-1}$, which fixes a left eigenvalue and
replaces a right one by a similar one, we may assume $v_1=1$. Then $v_2=-i\lambda$, and the second row gives:
\begin{itemize}
    \item for left eigenvalues, $j=-\lambda i\lambda$, whose solutions are $\pm\lambda_0$ with
    $\lambda_0=\tfrac{\sqrt{2}}{2}(i+j)$, with eigenvectors
    $\vect{v}_\pm=\big(1,\pm\tfrac{\sqrt{2}}{2}(1-k)\big)^t$;
    \item for right eigenvalues, $\lambda^2=k$. Passing to similarity classes, the right spectrum consists of $\lambda$ with
    $\lambda^4=-1$, or equivalently $|\lambda|=1$ and $\operatorname{Re}\lambda=\pm\tfrac{\sqrt{2}}{2}$.
\end{itemize}
In particular, $\pm\lambda_0$ are not right eigenvalues of $M$ over $\mathbb{H}$. Since
$\overline{M}=-M$, the vector $\vect{v}_\mp$ is an eigenvector of $\overline{M}$ for the left
eigenvalue $\pm\lambda_0$, so by Corollaries~\ref{cor:hidden-char} and~\ref{cor:vl-eigvec}, $\pm\lambda_0$ are hidden right
eigenvalues of $M$ with eigenvectors
$\overline{\vect{v}_\mp}\,\ell=\big(1,\mp\tfrac{\sqrt{2}}{2}(1+k)\big)^t\ell$.

By Corollary~\ref{cor:eigenspace-split}, $\mu\in\mathbb{H}$ is a right eigenvalue of $M$ over
$\mathbb{O}$ if and only if it is a right eigenvalue of $M$ over $\mathbb{H}$ or a left eigenvalue of
$\overline{M}$. Since the left eigenvalues of $\overline{M}=-M$ are $\pm\lambda_0$, this means that
$\mu^4=-1$ or $\mu=\pm\lambda_0$. The element $i\lambda_0 i^{-1}=\tfrac{\sqrt{2}}{2}(i-j)\in \mathbb{H}$, which is similar to
$\lambda_0$, satisfies neither condition, so the right spectrum of $M$ over $\mathbb{O}$ is not a union
of similarity classes. The reason is that the hidden right eigenvalues of $M$ are left eigenvalues of
$\overline{M}$ (Corollary~\ref{cor:hidden-char}), and the left spectrum $\{\pm\lambda_0\}$ of
$\overline{M}$ is not a union of similarity classes; compare Proposition~\ref{prop:rescaling}. This agrees with
Theorem~\ref{thm:2x2-hidden}: here $a+d=0$ and $\sigma_L(M)=\{\pm\lambda_0\}=-\sigma_L(M)$, so $M$ has no
hidden left eigenvalues, and its hidden right eigenvalues are $\overline{\mp\lambda_0}=\pm\lambda_0$.
\end{exmpl}

To our knowledge this has not been observed before, although it is implicit in the description of the right eigenvalues of $2\times2$ Hermitian octonionic matrices by Dray, Janesky and Manogue \cite[(43)]{DrayJaneskyManogue:2000a}: the imaginary part of a non-real right eigenvalue is orthogonal to the off-diagonal entry; see also Example~\ref{ex:herm2}.

In Example~\ref{ex:hidden-eigenvalues} the hidden right eigenvalues $\pm\lambda_0$ are pure, that is,
$\operatorname{Re}\lambda_0=0$ (see Section~\ref{sec:cd}), so $\overline{\lambda_0}=-\lambda_0$ and the set
$\{\pm\lambda_0\}$ is at least closed under $\lambda\mapsto\overline{\lambda}$. This fails in general, although $\sigma_R(M)$
is closed under $\lambda\mapsto\overline{\lambda}$. For
$M=\left(\begin{smallmatrix}-1&-i-j\\ j&0\end{smallmatrix}\right)$, comparing the two rows of
$M^t\vect{v}=\lambda\vect{v}$ shows that $\lambda\in\sigma_L(M^t)$ if and only if
$\lambda(-j)(\lambda+1)=-i-j$, so $-k\in\sigma_L(M^t)$ and $k\notin\sigma_L(M^t)$, and
$\pm k\notin\sigma_R(M)$, since $i$ (which is similar to $\pm k$) is not a root of the characteristic polynomial
$x^4+2x^3-x^2-2x+2$ of the complex adjoint matrix of $M$. Hence, by
Corollary~\ref{cor:hidden-char-transpose}(2), $k$ is a hidden right eigenvalue of $M$, while $-k$ is not
a right eigenvalue of $M$ over $\mathbb{O}$. Since $\overline{M}(i,1)^t=k(i,1)^t$,
Corollary~\ref{cor:vl-eigvec} gives the eigenvector $(-i\ell,\ell)^t$ for $k$.

\section{Hidden eigenvalues of Hermitian quaternionic matrices}\label{sec:hermitian}

In this section $A=\mathbb{H}$ and $\CD(A)=\mathbb{O}$, with $\gamma=-1$. Hermitian matrices with
entries in a quaternion subalgebra of $\mathbb{O}$ appear as a special case throughout the work on
Hermitian octonionic matrices cited in the introduction, and many of the statements below can be
found there, sometimes in a different form. Our aim is to show how these facts fit into the framework of hidden
eigenvalues.

Recall that $\sigma_L(M)$ and $\sigma_R(M)$ denote the sets of left and right eigenvalues of
$M\in \mathrm{M}_n(\mathbb{H})$ over $\mathbb{H}$, and write $M^*=\overline{M}^{\,t}$ for the
Hermitian conjugate of $M$. A real number $\lambda$ commutes with every octonion, so for $\lambda\in\mathbb{R}$ the left and
right eigenvalue equations coincide, both for eigenvectors in $\mathbb{H}^n$ and in $\mathbb{O}^n$.
By a \emph{real eigenvalue of $M$ over $\mathbb{O}$} we mean a real number $\lambda$ such that
$M\vect{x}=\lambda\vect{x}$ for some nonzero $\vect{x}\in\mathbb{O}^n$; this is the setting of
\cite{DrayManogue:1998,DrayManogueOkubo:2002,Rodman:2014}. Non-real eigenvalues with eigenvectors in
$\mathbb{O}^n$ are considered (in this section) only when they lie in $\mathbb{H}$, with our focus on those that are hidden.
We use the following standard facts about Hermitian quaternionic matrices.

\begin{thm}[{\cite[Lemma~1$_\mathbb{H}$]{DrayManogue:1998}, \cite[Corollary~6.2 and Remark~6.1]{Zhang:1997}}]\label{thm:herm-known}
Let $M\in \mathrm{M}_n(\mathbb{H})$ be Hermitian. Then $\sigma_R(M)\subset\mathbb{R}$, $M$ has $n$ real right
eigenvalues counted with multiplicity, and $M$ is positive definite (that is,
$\vect{u}^*M\vect{u}>0$ for all $0\neq\vect{u}\in\mathbb{H}^n$) if and only if
$\sigma_R(M)\subset(0,\infty)$; similarly for positive semidefinite matrices and $[0,\infty)$.
\end{thm}

\subsection{General observations}

The following is the key observation of Dray, Manogue and Okubo about quaternionic matrices over
$\mathbb{O}$.

\begin{thm}[{\cite[Section~3]{DrayManogueOkubo:2002}}]\label{thm:dmo}
Let $M\in \mathrm{M}_n(\mathbb{H})$ be Hermitian. Then $M(\ell\vect{v})=\ell(\overline{M}\vect{v})$ for every
$\vect{v}\in\mathbb{H}^n$, and the real eigenvalues of $M$ over $\mathbb{O}$ are the elements of
$\sigma_R(M)\cup\sigma_R(\overline{M})$. More precisely, for every $\lambda\in\mathbb{R}$, the eigenvectors of
$M$ over $\mathbb{O}$ for $\lambda$ are the nonzero vectors $\vect{u}+\ell\vect{v}$ with
$\vect{u},\vect{v}\in\mathbb{H}^n$, $M\vect{u}=\lambda\vect{u}$ and $\overline{M}\vect{v}=\lambda\vect{v}$.
\end{thm}

As noted after Lemma~\ref{lem:Avl}, the identity in Theorem~\ref{thm:dmo} is a special case of that
lemma, and Proposition~\ref{prop:cd-eigen-split} extends it to all
left and right eigenvalues in $A$, not only the real ones. For a Hermitian matrix we have
$\overline{M}=M^t$, and $M^t$ is again Hermitian; in particular, by Proposition~\ref{prop:transpose},
$\sigma_L(M^t)$ is closed under $\lambda\mapsto\overline{\lambda}$. Part~(1) of the following proposition is the Hermitian case
of Corollary~\ref{cor:hidden-char-transpose}(2), which for an arbitrary $M\in \mathrm{M}_n(\mathbb{H})$ says that
$\lambda$ is a hidden right eigenvalue if and only if $\overline{\lambda}\in\sigma_L(M^t)$ and
$\lambda\notin\sigma_R(M)$.

\begin{prop}\label{prop:herm-general}
Let $M\in \mathrm{M}_n(\mathbb{H})$ be Hermitian.
\begin{enumerate}
    \item An element $\lambda\in\mathbb{H}\setminus\mathbb{R}$ is a hidden right eigenvalue of $M$ if
    and only if $\lambda\in\sigma_L(M^t)$.
    \item A real number $\lambda$ is a hidden eigenvalue of $M$ if and only if
    $\lambda\in\sigma_R(M^t)\setminus\sigma_R(M)$.
\end{enumerate}
In particular, the real eigenvalues of $M$ over $\mathbb{O}$ are the elements of
$\sigma_R(M)\cup\sigma_R(M^t)$.
\end{prop}

\begin{proof}
Part~(1) is Corollary~\ref{cor:hidden-char-transpose}(2), since by Theorem~\ref{thm:herm-known} a
non-real $\lambda$ is never a right eigenvalue of $M$ over $\mathbb{H}$, and $\sigma_L(M^t)$ is closed
under $\lambda\mapsto\overline{\lambda}$. For real $\lambda$ the left and right
eigenvalue equations coincide and $\overline{\lambda}=\lambda$, so both parts of
Corollary~\ref{cor:hidden-char} reduce to $\lambda\in\sigma_R(M^t)\setminus\sigma_R(M)$. The last
statement is Theorem~\ref{thm:dmo}; it also follows from Corollary~\ref{cor:eigenspace-split}.
\end{proof}

\subsection{Positive definiteness}\label{subsec:posdef}

Following Rodman~\cite{Rodman:2014}, we say that a Hermitian matrix $M\in \mathrm{M}_n(\mathbb{H})$ is
\emph{positive definite over $\mathbb{O}$} (resp.\ \emph{positive semidefinite over $\mathbb{O}$}) if
$\operatorname{Re}\big(\vect{x}^*(M\vect{x})\big)>0$ (resp.\ $\geq 0$) for every nonzero
$\vect{x}\in\mathbb{O}^n$, where $\vect{x}^*(M\vect{x})=\sum_r\overline{x}_r\,(M\vect{x})_r$. Since
associators in $\mathbb{O}$ have zero real part, the expression $\operatorname{Re}\big(\vect{x}^*(M\vect{x})\big)$ does not depend on how the products
are bracketed \cite[Section~1]{Rodman:2014}. Rodman proved the following octonionic analogue of
Theorem~\ref{thm:herm-known}.

\begin{thm}[{\cite[Corollary~2.3]{Rodman:2014}}]\label{thm:rodman}
A Hermitian matrix in $\mathrm{M}_n(\mathbb{O})$ is positive definite (resp.\ positive semidefinite) if and
only if all its real eigenvalues are positive (resp.\ nonnegative).
\end{thm}

We now show that a Hermitian
$M\in \mathrm{M}_n(\mathbb{H})$ is positive definite over $\mathbb{O}$ if and only if $M$ and $M^t$ are
positive definite over $\mathbb{H}$. This also follows easily from Theorems~\ref{thm:dmo}, \ref{thm:rodman} and~\ref{thm:herm-known}, but the following lemma and proposition give a direct proof, avoiding the
min--max argument behind Theorem~\ref{thm:rodman}, and can produce explicit vectors on which the form is
not positive.

\begin{lem}\label{lem:herm-quadratic-form}
Let $M\in \mathrm{M}_n(\mathbb{H})$ be Hermitian, and let $\vect{x}=\vect{u}+\vect{v}\ell$ with
$\vect{u},\vect{v}\in\mathbb{H}^n$. Then
\begin{equation}\label{eq:herm-form}
\operatorname{Re}\big(\vect{x}^*(M\vect{x})\big)=\vect{u}^*M\vect{u}
+\vect{v}^{t}M^t\,\overline{\vect{v}}.
\end{equation}
\end{lem}

\begin{proof}
By Lemma~\ref{lem:Avl} and $\overline{M}=M^t$, we have $M\vect{x}=M\vect{u}+\vect{w}\ell$ with
$\vect{w}=\overline{M^t\,\overline{\vect{v}}}$. For each $r$, the product rule
\eqref{eq:cd-mult-rule} with $\gamma=-1$ shows that the $\mathbb{H}$-component of
$\overline{x}_r\,(M\vect{x})_r=(\overline{u}_r-v_r\ell)\big((M\vect{u})_r+w_r\ell\big)$ is
$\overline{u}_r(M\vect{u})_r+\overline{w}_r\,v_r$. The real part of an element $q+s\ell$ is the real
part of $q$, so
\begin{equation}\label{eq:herm-form-proof}
\operatorname{Re}\big(\vect{x}^*(M\vect{x})\big)=\operatorname{Re}\big(\vect{u}^*M\vect{u}\big)
+\sum_r\operatorname{Re}\big(v_r\,\overline{w}_r\big)
=\vect{u}^*M\vect{u}+\operatorname{Re}\big(\vect{v}^{t}M^t\,\overline{\vect{v}}\big),
\end{equation}
using $\operatorname{Re}(ab)=\operatorname{Re}(ba)$ and $\overline{w}_r=(M^t\overline{\vect{v}})_r$.
The last term of \eqref{eq:herm-form-proof} is real because $M^t$ is Hermitian.
\end{proof}

\begin{prop}\label{prop:herm-posdef}
A Hermitian matrix $M\in \mathrm{M}_n(\mathbb{H})$ is positive definite (resp.\ positive semidefinite) over
$\mathbb{O}$ if and only if both $M$ and $M^t$ are positive definite (resp.\ positive semidefinite)
over $\mathbb{H}$, that is, if and only if $\sigma_R(M)\cup\sigma_R(M^t)\subset(0,\infty)$
(resp.\ $[0,\infty)$).
\end{prop}

\begin{proof}
Taking $\vect{v}=0$, and then $\vect{u}=0$, in Lemma~\ref{lem:herm-quadratic-form} shows that $M$ and
$M^t$ are positive definite over $\mathbb{H}$ if $M$ is positive definite over $\mathbb{O}$.
Conversely, if $M$ and $M^t$ are positive definite over $\mathbb{H}$, the right-hand side of
\eqref{eq:herm-form} is a sum of two nonnegative terms that vanishes only when $\vect{u}=\vect{v}=0$. The
semidefinite case is the same, and the description by eigenvalues is
Theorem~\ref{thm:herm-known}.
\end{proof}

The matrix $R$ in the following example is, up to an automorphism of $\mathbb{O}$, the matrix that
Rodman used in the proof of \cite[Lemma~2.7]{Rodman:2014} to show that a matrix of the form
$\vect{u}\vect{u}^*$ with $\vect{u}\in\mathbb{O}^3$ need not be positive semidefinite. Compare also the remark at the end of \cite[Section~6]{DrayManogue:1998} that for
some singular quaternionic matrices only one of the two families of real eigenvalues contains~$0$.

\begin{exmpl}\label{ex:herm-posdef}
Let $\vect{w}=(1,i,j)^t$ and
\[R=\begin{pmatrix}1&i&j\\ -i&1&k\\ -j&-k&1\end{pmatrix}.\]
The entries $1,i,j$ of $\vect{w}$ are pairwise orthogonal with respect to the inner product
$\langle x,y\rangle=\operatorname{Re}(x\overline{y})$ of Section~\ref{sec:cd}, so
$w_s\overline{w}_r=-w_r\overline{w}_s$ for $r\neq s$. Hence $R^t=\vect{w}\vect{w}^*$ and
$R=2I-\vect{w}\vect{w}^*$. Since $\vect{w}^*\vect{w}=3$, the matrix $\vect{w}\vect{w}^*$ acts as
multiplication by $3$ on $\vect{w}$ and as $0$ on its orthogonal complement, so
the right eigenvalues of $R^t$, counted with multiplicity, are $0,0,3$, and those of $R=2I-R^t$ are
$-1,2,2$. Thus $\sigma_R(R^t)=\{0,3\}$ and $\sigma_R(R)=\{-1,2\}$.

This recovers Rodman's observation: for $\vect{x}=\overline{\vect{w}}\ell=(\ell,-i\ell,-j\ell)^t$, one
checks using $(p\ell)(q\ell)=-\overline{q}p$ that $\vect{x}\vect{x}^*=R$, which is not positive
semidefinite even on $\mathbb{H}^3$, since $R\vect{w}=2\vect{w}-\vect{w}(\vect{w}^*\vect{w})=-\vect{w}$ and
hence $\vect{w}^*R\vect{w}=-3$.

Now consider the transpose $R^t=\vect{w}\vect{w}^*$, which is positive semidefinite over
$\mathbb{H}$. By Proposition~\ref{prop:herm-general}, its real hidden eigenvalues are
$\sigma_R(R)\setminus\sigma_R(R^t)=\{-1,2\}$, so by Proposition~\ref{prop:herm-posdef} it is not
positive semidefinite over $\mathbb{O}$. Explicitly, Lemma~\ref{lem:herm-quadratic-form} with
$\vect{u}=0$ and $\overline{\vect{v}}=\vect{w}$ gives
$\operatorname{Re}\big(\vect{x}^*(R^t\vect{x})\big)=\vect{w}^*R\vect{w}=-3$.

Shifting by the identity gives a matrix that is positive definite over $\mathbb{H}$ but not over
$\mathbb{O}$. Let
\[M=I+R^t=I+\vect{w}\vect{w}^*=\begin{pmatrix}2&-i&-j\\ i&2&-k\\ j&k&2\end{pmatrix}.\]
Then the right eigenvalues of $M$, counted with multiplicity, are $1,1,4$, so $M$ is invertible and
positive definite over $\mathbb{H}$, while those of $M^t=I+R$ are $0,3,3$, so $\sigma_R(M^t)=\{0,3\}$. By Proposition~\ref{prop:herm-general}, $0$ and $3$ are real
hidden eigenvalues of $M$, and by Corollary~\ref{cor:vl-eigvec}, since $M^t\vect{w}=0$, we have
$M\vect{x}=M(\overline{\vect{w}}\ell)=0$. Thus left multiplication by $M$ is not injective on
$\mathbb{O}^3$, and $M$ is not positive definite over $\mathbb{O}$.
\end{exmpl}

For $n=2$ there is no such example: a Hermitian matrix $M\in\mathrm{M}_2(\mathbb{H})$ is positive
definite (resp.\ positive semidefinite) over $\mathbb{O}$ if and only if it is positive definite
(resp.\ positive semidefinite) over $\mathbb{H}$. Indeed, $\sigma_R(M^t)=\sigma_R(M)$ by
Proposition~\ref{prop:herm2}(3) below, so this follows from Proposition~\ref{prop:herm-posdef}; see
also \cite[Lemma~2.7]{Rodman:2014}.

\subsection{The \texorpdfstring{$2\times2$}{2x2} case}

The eigenvalue problem for $2\times2$ Hermitian octonionic matrices was solved completely by Dray,
Janesky and Manogue \cite[Section~3]{DrayJaneskyManogue:2000a}, building on
\cite[Section~5]{DrayManogue:1998}: the real eigenvalues of
$\left(\begin{smallmatrix}p&\overline{a}\\ a&m\end{smallmatrix}\right)$ over $\mathbb{O}$ are the roots of
$(\lambda-p)(\lambda-m)=|a|^2$ \cite[Lemma~1$_{\mathbb{O}2}$]{DrayManogue:1998}, and non-real eigenvalues with
eigenvectors in $\mathbb{O}^2$ occur only when $p=m$ and $\operatorname{Re}a=0$
\cite[Lemmas~1 and~3]{DrayJaneskyManogue:2000a}. Their results, specialized to quaternionic matrices,
contain all the statements of this subsection; we include them to show how they appear from the point
of view of hidden eigenvalues. For Hermitian matrices, the description of the left spectrum by Huang and
So reads as follows (see also \cite[(7)]{DrayManogue:1998} and \cite[Example~5.3]{Zhang:1997}).

\begin{lem}[{\cite[Theorem~3.2]{HuangSo:2001}, \cite[Section~3a]{DrayJaneskyManogue:2000a}}]\label{lem:herm2-left}
Let $N=\begin{pmatrix}p&\overline{b}\\ b&m\end{pmatrix}$ with $p,m\in\mathbb{R}$ and
$0\neq b\in\mathbb{H}$. If $p=m$ and $\operatorname{Re}b=0$, then
\[\sigma_L(N)=\{p+\mu : |\mu|=|b|,\ \langle\mu,b\rangle=0\},\]
where $\langle x,y\rangle=\operatorname{Re}(x\overline{y})$ is the inner product of Section~\ref{sec:cd}.
Otherwise, $\sigma_L(N)=\{\lambda\in\mathbb{R} : (\lambda-p)(\lambda-m)=|b|^2\}$.
\end{lem}

\begin{proof}
By \cite[Theorem~3.2]{HuangSo:2001}, $\sigma_L(N)$ is infinite exactly when $p=m$ and
$\operatorname{Re}b=0$, and is then the stated set. Otherwise, $N$ has no non-real eigenvalues
\cite[Lemma~1]{DrayJaneskyManogue:2000a}, and its real eigenvalues are the roots of
$(\lambda-p)(\lambda-m)=|b|^2$.
\end{proof}

\begin{prop}[{cf.\ \cite[Section~5]{DrayManogue:1998}, \cite[Section~3]{DrayJaneskyManogue:2000a}}]\label{prop:herm2}
Let $M=\begin{pmatrix}p&\overline{a}\\ a&m\end{pmatrix}$ with $p,m\in\mathbb{R}$ and
$0\neq a\in\mathbb{H}$.
\begin{enumerate}
    \item $M$ has no hidden left eigenvalues.
    \item $M$ has a hidden right eigenvalue if and only if $p=m$ and $\operatorname{Re}a=0$. In that
    case, the hidden right eigenvalues of $M$ are the elements $p+\mu$ with $\mu\notin\mathbb{R}$,
    $|\mu|=|a|$ and $\langle\mu,a\rangle=0$.
    \item $\sigma_R(M^t)=\sigma_R(M)$. In particular, $M$ has no real hidden eigenvalues, and $M$ is
    positive definite over $\mathbb{H}$ if and only if it is positive definite over $\mathbb{O}$.
\end{enumerate}
\end{prop}

\begin{proof}
By Lemma~\ref{lem:herm2-left}, $\sigma_L(M)$ is invariant under $\lambda\mapsto p+m-\lambda$: in the
infinite case $p=m$ and $\mu\mapsto-\mu$ preserves $|\mu|$ and $\langle\mu,a\rangle$, and in the finite case
the two real roots of $(\lambda-p)(\lambda-m)=|a|^2$ sum to $p+m$. Hence
$\sigma_L(M^t)=\sigma_L(M)$ by Lemma~\ref{lem:2x2-transpose}. Since $M$ and $M^t=\overline{M}$ are
Hermitian, Theorem~\ref{thm:herm-known} gives $\sigma_R(N)=\sigma_L(N)\cap\mathbb{R}$ for $N\in\{M,M^t\}$, so
$\sigma_R(M^t)=\sigma_R(M)$. Hence $M$ has no real hidden eigenvalues by
Proposition~\ref{prop:herm-general}(2), and the rest of (3) follows from
Proposition~\ref{prop:herm-posdef}. Now (1) follows from Theorem~\ref{thm:2x2-hidden}(2), and (2) from
Proposition~\ref{prop:herm-general}(1) and Lemma~\ref{lem:herm2-left}.
\end{proof}

By part~(2), the octonionic right eigenvectors of \cite{DrayJaneskyManogue:2000a} with eigenvalue in
$\mathbb{H}\setminus\mathbb{R}$ are exactly the eigenvectors of the hidden right eigenvalues, and lie in
$\mathbb{H}^2\ell$ by Corollary~\ref{cor:u-part-is-zero}; part~(1) can also be read off from
\cite[Lemmas~1 and~2]{DrayJaneskyManogue:2000a}.

The excluded case $a=0$ is the case $bc=0$ of Theorem~\ref{thm:2x2-hidden}: then
$M=\operatorname{diag}(p,m)$ has no hidden left or right eigenvalues, and $\sigma_R(M^t)=\sigma_R(M)=\{p,m\}$. Together
with Proposition~\ref{prop:herm2}, this covers every $2\times2$ Hermitian quaternionic matrix.

\begin{exmpl}\label{ex:herm2}
Let $M=\begin{pmatrix}0&-i\\ i&0\end{pmatrix}$, so $p=m=0$ and $a=i$; this is the matrix of
\cite[(20)]{DrayJaneskyManogue:2000a} shifted by $-I$. By Proposition~\ref{prop:herm2}, the hidden
right eigenvalues of $M$ are the non-real elements $\mu=x_0+x_2j+x_3k$ with
$x_0^2+x_2^2+x_3^2=1$. For instance, $\lambda=\frac{\sqrt{2}}{2}(1+j)$ satisfies
$M^t\vect{u}=\lambda\vect{u}$ for $\vect{u}=\big(\tfrac{\sqrt{2}}{2}(i+k),1\big)^t$, so by
Corollary~\ref{cor:vl-eigvec},
\[M\begin{pmatrix}-\frac{\sqrt{2}}{2}(i+k)\ell\\ \ell\end{pmatrix}
=\begin{pmatrix}-\frac{\sqrt{2}}{2}(i+k)\ell\\ \ell\end{pmatrix}\lambda.\]
The same $\lambda$ is also an ordinary left eigenvalue of $M$, with eigenvector
$\big(1,\tfrac{\sqrt{2}}{2}(i+k)\big)^t\in\mathbb{H}^2$.
\end{exmpl}

\subsection{The \texorpdfstring{$3\times3$}{3x3} case}

For a Hermitian matrix $X\in \mathrm{M}_3(\mathbb{O})$ we write
\[\det X=x_{11}x_{22}x_{33}-x_{11}|x_{23}|^2-x_{22}|x_{13}|^2-x_{33}|x_{12}|^2
+2\operatorname{Re}(x_{12}x_{23}x_{31}),\]
which is well defined since $\operatorname{Re}\big((xy)z\big)=\operatorname{Re}\big(x(yz)\big)$. This
is the determinant of the exceptional Jordan algebra used in \cite[(48)]{DrayManogue:1998} (the real
part being invariant under cyclic permutations), and for $X\in \mathrm{M}_3(\mathbb{H})$ it is the Moore
determinant $\operatorname{Mdet}X$, which equals the product of the right eigenvalues of $X$
\cite[proof of Theorem~10]{Aslaksen:1996}. Throughout this subsection, $\det$ denotes this determinant. Hence, for
quaternionic $X$, $\chi_X(\lambda)=\det(\lambda I-X)$ is a monic real cubic whose roots are the
elements of $\sigma_R(X)$. We identify $\operatorname{Im}\mathbb{H}$ with $\mathbb{R}^3$, with the usual
inner product and cross product.

Dray and Manogue showed that the real eigenvalues $\lambda$ of a $3\times3$ Hermitian octonionic
matrix $X$ satisfy $\det(\lambda I-X)=r$ for one of the two roots $r$ of a quadratic equation
\cite[Lemma~1$_{\mathbb{O}3}$]{DrayManogue:1998}; for quaternionic $X$ these roots are $0$ and
$\det\overline{X}-\det X$, and the second family of real eigenvalues consists of the eigenvalues of
$\overline{X}$ over $\mathbb{H}$ \cite[Corollary~2 and the discussion following it]{DrayManogue:1998}.
The following proposition restates this in the present language; the identity for $\chi_{M^t}$ is
the quaternionic case of \cite[(64)]{DrayManogue:1998},\footnote{In the notation of
\cite[(19) and (47)]{DrayManogue:1998}, with $\Phi(a,b,c)=\tfrac12\operatorname{Re}([a,\overline{b}]c)$ and
$a=m_{12}$, $b=m_{31}$, $c=m_{23}$, one finds $\tau(M)=\Phi(a,b,c)$, so that
\cite[(64)]{DrayManogue:1998} reads $\det\overline{M}=\det M-4\tau(M)$. The same convention and identity
appear in \cite[(13.96) and (13.98)]{DrayManogue:2015}. For the matrix $M$ of
Example~\ref{ex:herm-posdef}, $\det M=4$, $\det\overline{M}=0$ and $\tau(M)=1$. The letter $\tau$ is
also used by Okubo \cite{Okubo:1999} for a related but different quantity.} and we include its short
proof.

\begin{prop}[{\cite[Section~6]{DrayManogue:1998}}]\label{prop:herm3}
Let $M=\begin{pmatrix}p_1&\overline{a}_1&\overline{a}_2\\ a_1&p_2&\overline{a}_3\\
a_2&a_3&p_3\end{pmatrix}$ with $p_r\in\mathbb{R}$ and $a_r\in\mathbb{H}$, and let
$\tau(M)=\langle\operatorname{Im}a_1,\operatorname{Im}a_2\times\operatorname{Im}a_3\rangle$. Then
\[\chi_{M^t}(\lambda)=\chi_M(\lambda)+4\tau(M).\]
Consequently:
\begin{enumerate}
    \item If $\tau(M)\neq0$, then $\sigma_R(M)\cap\sigma_R(M^t)=\emptyset$, and the three real eigenvalues of
    $M^t$, counted with multiplicity, are real hidden eigenvalues of $M$, both left and right. In particular, the real
    eigenvalues of $M$ over $\mathbb{O}$ are the six roots of $\chi_M$ and $\chi_{M^t}$, counted with multiplicity.
    \item If $\tau(M)=0$, then $\sigma_R(M^t)=\sigma_R(M)$, and $M$ has no real hidden eigenvalues.
\end{enumerate}
\end{prop}

\begin{proof}
The matrices $\lambda I-M$ and $\lambda I-M^t$ have the same diagonal entries and the same norms of
off-diagonal entries, so
\[\chi_{M^t}(\lambda)-\chi_M(\lambda)=2\operatorname{Re}(\overline{a}_1\,\overline{a}_3\,a_2)
-2\operatorname{Re}(a_1a_3\overline{a}_2)=2\operatorname{Re}\big(a_1[\overline{a}_2,a_3]\big),\]
using $\operatorname{Re}(\overline{x})=\operatorname{Re}(x)$ and the cyclic invariance of
$\operatorname{Re}$. Since $[x,y]=2\operatorname{Im}x\times\operatorname{Im}y$ for quaternions and
$\operatorname{Re}(xz)=-\langle\operatorname{Im}x,z\rangle$ for $z$ pure, this equals $4\tau(M)$ (using $\operatorname{Im}\overline{a}_2=-\operatorname{Im}a_2$). Two
polynomials that differ by a nonzero constant have no common root, so (1) and (2) follow from
Proposition~\ref{prop:herm-general}(2).
\end{proof}

Ogievetski\u{\i} \cite{Ogievetskii:1981} found a sixth-order polynomial satisfied by the real
eigenvalues of a $3\times3$ Hermitian octonionic matrix, and Okubo \cite{Okubo:1999} analyzed the
two families for Hurwitz algebras over arbitrary fields of characteristic not $2$; for quaternionic
$M$, Proposition~\ref{prop:herm3} identifies this sextic as $\chi_M\chi_{M^t}$. For the matrix of
Example~\ref{ex:herm-posdef}, $a_1=i$, $a_2=j$, $a_3=k$ and $\tau(M)=1$, so
$\chi_M(\lambda)=(\lambda-1)^2(\lambda-4)$ and $\chi_{M^t}(\lambda)=\chi_M(\lambda)+4=\lambda(\lambda-3)^2$.
Thus, unlike in the $2\times2$ case (Proposition~\ref{prop:herm2}), a $3\times3$ Hermitian matrix with
$\tau(M)\neq0$ has real hidden eigenvalues, each of which is both a hidden left and a hidden right
eigenvalue, and it can also have non-real hidden left eigenvalues, as the next example shows.
Non-real eigenvalues of $3\times3$ Hermitian octonionic matrices were studied in
\cite[Section~5]{DrayJaneskyManogue:2000a}, \cite{DrayJaneskyManogue:2000b} and
\cite{GillowWilesDray:2010}.

\begin{exmpl}\label{ex:herm3-left}
Let
\[M=\begin{pmatrix}0&k&-j-k\\ -k&0&1+i\\ j+k&1-i&0\end{pmatrix}.\]
Then $M$ is Hermitian, and $\overline{M}\,\vect{w}=i\,\vect{w}$ for $\vect{w}=(1,j,0)^t$. We claim that $-i$ is not a left eigenvalue of $M$. Suppose
$M\vect{u}=-i\vect{u}$ with $\vect{u}=(u_1,u_2,u_3)^t\in\mathbb{H}^3$. Multiplying the first row on the
left by $i$ gives $u_1=-ju_2+(j-k)u_3$. Substituting into the second row,
$-ku_1=-iu_2+(i-1)u_3$, so the second row becomes $-iu_2+2iu_3=-iu_2$, and hence $u_3=0$ and
$u_1=-ju_2$. The third row then reads $-(j+k)ju_2+(1-i)u_2=2u_2=0$, so $\vect{u}=0$. By
Corollaries~\ref{cor:hidden-char}(1) and~\ref{cor:vl-eigvec}, $-i$ is a hidden left eigenvalue of $M$, with eigenvector
$\overline{\vect{w}}\,\ell=(\ell,-j\ell,0)^t$. Here $\tau(M)=\langle -k,(j+k)\times(-i)\rangle=-1$.
\end{exmpl}

\begin{ques}\label{ques:herm}
\begin{enumerate} 
    \item For a Hermitian matrix $M\in \mathrm{M}_n(\mathbb{H})$ with $n\geq4$, when do $M$ and $M^t$
    have the same right eigenvalues (which are real), and how many real hidden eigenvalues can $M$ have? (For Hermitian octonionic
    matrices with $n\ge4$, see the numerical observations in \cite[Section~4]{Tian:2000}.)
    \item By Example~\ref{ex:herm3-left}, unlike the case $n=2$, a $3\times3$ Hermitian matrix
    over $\mathbb{H}$ can have non-real hidden left eigenvalues. Can these be described explicitly?
\end{enumerate}
\end{ques}

\section*{Acknowledgments}
The authors thank Adam Chapman for suggesting this line of research, and thank him, Ilan Levin and Uzi Vishne for helpful discussions and suggestions.

\section*{Statements and declarations}
\subsection*{Data availability}
Data sharing is not applicable to this paper, which is purely theoretical: no datasets were generated or analyzed during the current study.

\subsection*{Use of generative artificial intelligence}
The authors consulted ChatGPT (OpenAI), Claude (Anthropic) and Gemini (Google) in formulating proofs and in preparing this manuscript. The research questions and ideas originate with the authors, who take full responsibility for the correctness and coherence of the paper.

\bibliographystyle{abbrv}
\bibliography{hidden_bib}

@article{Aslaksen:1996,
  author  = {Aslaksen, Helmer},
  title   = {Quaternionic determinants},
  journal = {Math. Intelligencer},
  volume  = {18},
  number  = {3},
  pages   = {57--65},
  year    = {1996},
}

@article{Brenner:1951,
  author  = {Brenner, J. L.},
  title   = {Matrices of quaternions},
  journal = {Pacific J. Math.},
  volume  = {1},
  pages   = {329--335},
  year    = {1951},
  doi     = {10.2140/pjm.1951.1.329},
}

@Article{Chapman:2020a,
 Author = {Adam {Chapman}},
 Title = {{Polynomial equations over octonion algebras}},
 FJournal = {{Journal of Algebra and its Applications}},
 Journal = {{J. Algebra Appl.}},
 ISSN = {0219-4988; 1793-6829/e},
 Volume = {19},
 Number = {6},
 Pages = {Paper No. 2050102, 10 pp.},
 Year = {2020},
 Publisher = {World Scientific, Singapore},
 Language = {English},
 MSC2010 = {17D05 15A18 15B33},
 Zbl = {1450.17012}
}

@article{ChapmanLevinVishkautsan:2027,
  author  = {Chapman, Adam and Levin, Ilan and Vishkautsan, Solomon},
  title   = {General polynomials and eigenvalues over {C}ayley--{D}ickson algebras},
  journal = {Commun. Math.},
  volume  = {35},
  number  = {2},
  pages   = {Paper No. 4},
  year    = {2027},
  doi     = {10.46298/cm.18874},
  note    = {arXiv:2607.23613},
}

@article{ChapmanVishkautsan:2025a,
  author  = {Chapman, Adam and Vishkautsan, Solomon},
  title   = {Roots and right factors of polynomials and left eigenvalues of matrices over {C}ayley--{D}ickson algebras},
  journal = {Commun. Math.},
  volume  = {33},
  number  = {3},
  pages   = {Paper No. 1, 11 pp.},
  year    = {2025},
  doi     = {10.46298/cm.12613},
}

@misc{ChapmanVishkautsan:2025b,
  author       = {Chapman, Adam and Vishkautsan, Solomon},
  title        = {Recurrence relations over division algebras},
  howpublished = {arXiv:2509.17826},
  year         = {2025},
}

@book{Cohn:1995,
  author    = {Cohn, P. M.},
  title     = {Skew Fields: Theory of General Division Rings},
  series    = {Encyclopedia of Mathematics and its Applications},
  volume    = {57},
  publisher = {Cambridge University Press},
  address   = {Cambridge},
  year      = {1995},
}

@article{DrayJaneskyManogue:2000a,
  author  = {Dray, Tevian and Janesky, Jason and Manogue, Corinne A.},
  title   = {Octonionic {H}ermitian matrices with non-real eigenvalues},
  journal = {Adv. Appl. Clifford Algebr.},
  volume  = {10},
  number  = {2},
  pages   = {193--216},
  year    = {2000},
  doi     = {10.1007/s00006-000-0003-1},
  note    = {arXiv:math/0006069},
}

@misc{DrayJaneskyManogue:2000b,
  author  = {Dray, Tevian and Janesky, Jason and Manogue, Corinne A.},
  title   = {Some properties of {$3\times 3$} octonionic {H}ermitian matrices with non-real eigenvalues},
  howpublished = {arXiv:math/0010255},
  year    = {2000},
}

@article{DrayManogue:1998,
  author  = {Dray, Tevian and Manogue, Corinne A.},
  title   = {The octonionic eigenvalue problem},
  journal = {Adv. Appl. Clifford Algebr.},
  volume  = {8},
  number  = {2},
  pages   = {341--364},
  year    = {1998},
  doi     = {10.1007/BF03043104},
  note    = {arXiv:math/9807126},
}

@book {DrayManogue:2015,
    AUTHOR = {Dray, Tevian and Manogue, Corinne A.},
     TITLE = {The Geometry of the Octonions},
 PUBLISHER = {World Scientific Publishing Co. Pte. Ltd., Hackensack, NJ},
      YEAR = {2015},
     PAGES = {xviii+210},
      ISBN = {978-981-4401-81-4},
   MRCLASS = {17A75 (11R52 20G20 22E46 22E70 81Q60)},
  MRNUMBER = {3361898},
MRREVIEWER = {Alberto\ Elduque},
       DOI = {10.1142/8456},
       URL = {https://doi.org/10.1142/8456},
}

@article{DrayManogueOkubo:2002,
  author  = {Dray, Tevian and Manogue, Corinne A. and Okubo, Susumu},
  title   = {Orthonormal eigenbases over the octonions},
  journal = {Algebras Groups Geom.},
  volume  = {19},
  number  = {2},
  pages   = {163--180},
  year    = {2002},
  note    = {arXiv:math/0106021},
}

@article{GillowWilesDray:2010,
  author  = {Gillow-Wiles, Henry and Dray, Tevian},
  title   = {Finding {$3\times 3$} {H}ermitian matrices over the octonions with imaginary eigenvalues},
  journal = {Adv. Appl. Clifford Algebr.},
  volume  = {20},
  number  = {2},
  pages   = {247--254},
  year    = {2010},
  doi     = {10.1007/s00006-010-0201-4},
}

@article {HuangSo:2001,
    AUTHOR = {Huang, Liping and So, Wasin},
     TITLE = {On left eigenvalues of a quaternionic matrix},
   JOURNAL = {Linear Algebra Appl.},
  FJOURNAL = {Linear Algebra and its Applications},
    VOLUME = {323},
      YEAR = {2001},
    NUMBER = {1--3},
     PAGES = {105--116},
      ISSN = {0024-3795},
   MRCLASS = {15A18 (15A33)},
  MRNUMBER = {1809762},
MRREVIEWER = {Fuzhen Zhang},
       DOI = {10.1016/S0024-3795(00)00246-9},
       URL = {https://doi.org/10.1016/S0024-3795(00)00246-9},
}

@book {KnusEtAl:1998,
    AUTHOR = {Knus, Max-Albert and Merkurjev, Alexander and Rost, Markus and
              Tignol, Jean-Pierre},
     TITLE = {The Book of Involutions},
    SERIES = {American Mathematical Society Colloquium Publications},
    VOLUME = {44},
      NOTE = {With a preface in French by J. Tits},
 PUBLISHER = {American Mathematical Society, Providence, RI},
      YEAR = {1998},
     PAGES = {xxii+593},
      ISBN = {0-8218-0904-0},
   MRCLASS = {16K20 (11E39 11E57 11E72 11E88 16W10 20G10)},
  MRNUMBER = {1632779},
MRREVIEWER = {A. R. Wadsworth},
       DOI = {10.1090/coll/044},
       URL = {https://doi.org/10.1090/coll/044},
}

@article {Lee:1949,
    AUTHOR = {Lee, H. C.},
     TITLE = {Eigenvalues and canonical forms of matrices with quaternion
              coefficients},
   JOURNAL = {Proc. Roy. Irish Acad. Sect. A},
    VOLUME = {52},
      YEAR = {1949},
     PAGES = {253--260},
   MRCLASS = {09.0X},
  MRNUMBER = {0036738 (12,153i)},
MRREVIEWER = {W. Givens},
}

@article{MaciasVirgosPereiraSaez:2013,
  author  = {Mac\'{\i}as-Virg\'{o}s, Enrique and Pereira-S\'{a}ez, Mar\'{\i}a Jos\'{e}},
  title   = {Cayley--{H}amilton theorem for left eigenvalues of {$3\times 3$} quaternionic matrices},
  journal = {Spec. Matrices},
  volume  = {2},
  number  = {1},
  pages   = {11--18},
  year    = {2014},
  doi     = {10.2478/spma-2014-0002},
}

@article{Ogievetskii:1981,
  author  = {Ogievetski{\u\i}, O. V.},
  title   = {The characteristic equation for {$3\times 3$} matrices over octaves},
  journal = {Russian Math. Surveys},
  volume  = {36},
  number  = {2},
  pages   = {189--190},
  year    = {1981},
}

@article{Okubo:1999,
  author  = {Okubo, Susumu},
  title   = {Eigenvalue problem for symmetric {$3\times 3$} octonionic matrix},
  journal = {Adv. Appl. Clifford Algebr.},
  volume  = {9},
  number  = {1},
  pages   = {131--176},
  year    = {1999},
  doi     = {10.1007/BF03041945},
}

@article{Rodman:2014,
  author  = {Rodman, Leiba},
  title   = {Hermitian octonion matrices and numerical ranges},
  journal = {Electron. J. Linear Algebra},
  volume  = {27},
  pages   = {515--533},
  year    = {2014},
  doi     = {10.13001/1081-3810.1634},
}

@article {Schafer:1954,
    AUTHOR = {Schafer, R. D.},
     TITLE = {On the algebras formed by the {C}ayley--{D}ickson process},
   JOURNAL = {Amer. J. Math.},
  FJOURNAL = {American Journal of Mathematics},
    VOLUME = {76},
      YEAR = {1954},
     PAGES = {435--446},
      ISSN = {0002-9327,1080-6377},
   MRCLASS = {09.1X},
  MRNUMBER = {61098},
MRREVIEWER = {I.\ M. H. Etherington},
       DOI = {10.2307/2372583},
       URL = {https://doi.org/10.2307/2372583},
}

@book{Schafer:1966,
  author    = {Schafer, Richard D.},
  title     = {An Introduction to Nonassociative Algebras},
  series    = {Pure and Applied Mathematics},
  volume    = {22},
  publisher = {Academic Press},
  address   = {New York--London},
  year      = {1966},
  note      = {Corrected reprint: Dover Publications, New York, 1995},
}

@article{So:2005,
  author  = {So, Wasin},
  title   = {Quaternionic left eigenvalue problem},
  journal = {Southeast Asian Bull. Math.},
  volume  = {29},
  number  = {3},
  pages   = {555--565},
  year    = {2005},
}

@book {SpringerVeldkamp:2000,
    AUTHOR = {Springer, Tonny A. and Veldkamp, Ferdinand D.},
     TITLE = {Octonions, {J}ordan Algebras and Exceptional Groups},
    SERIES = {Springer Monographs in Mathematics},
 PUBLISHER = {Springer-Verlag, Berlin},
      YEAR = {2000},
     PAGES = {viii+208},
      ISBN = {3-540-66337-1},
   MRCLASS = {17A75 (17C10 17C30 20G15)},
  MRNUMBER = {1763974},
MRREVIEWER = {Plamen Koshlukov},
       DOI = {10.1007/978-3-662-12622-6},
       URL = {https://doi.org/10.1007/978-3-662-12622-6},
}

@article{Tian:2000,
  author  = {Tian, Yongge},
  title   = {Matrix representations of octonions and their applications},
  journal = {Adv. Appl. Clifford Algebr.},
  volume  = {10},
  number  = {1},
  pages   = {61--90},
  year    = {2000},
  doi     = {10.1007/BF03042010},
  note    = {arXiv:math/0003166},
}

@article {Wood:1985,
	AUTHOR = {Wood, R. M. W.},
	TITLE = {Quaternionic eigenvalues},
	JOURNAL = {Bull. London Math. Soc.},
	FJOURNAL = {The Bulletin of the London Mathematical Society},
	VOLUME = {17},
	YEAR = {1985},
	NUMBER = {2},
	PAGES = {137--138},
	ISSN = {0024-6093},
	MRCLASS = {15A33 (15A18)},
	MRNUMBER = {806238},
	MRREVIEWER = {George P. Barker},
	DOI = {10.1112/blms/17.2.137},
	URL = {https://doi.org/10.1112/blms/17.2.137},
}

@article {Zhang:1997,
	AUTHOR = {Zhang, Fuzhen},
	TITLE = {Quaternions and matrices of quaternions},
	JOURNAL = {Linear Algebra Appl.},
	FJOURNAL = {Linear Algebra and its Applications},
	VOLUME = {251},
	YEAR = {1997},
	PAGES = {21--57},
	ISSN = {0024-3795},
	MRCLASS = {15A33 (16K20)},
	MRNUMBER = {1421264},
	MRREVIEWER = {Walter S. Sizer},
	DOI = {10.1016/0024-3795(95)00543-9},
	URL = {https://doi.org/10.1016/0024-3795(95)00543-9},
}

@article{AhmadAli:2018,
  author  = {Ahmad, Sk. Safique and Ali, Istkhar},
  title   = {Localization theorems for matrices and bounds for the zeros of polynomials over quaternion division algebra},
  journal = {Filomat},
  volume  = {32},
  number  = {2},
  pages   = {553--573},
  year    = {2018},
  doi     = {10.2298/FIL1802553A},
}

@article{FlautNechifor:2023,
  author  = {Flaut, Cristina and Nechifor, Ana},
  title   = {Remarks regarding eigenvalues and fixed points in some algebras obtained by the {C}ayley--{D}ickson process},
  journal = {Filomat},
  volume  = {37},
  number  = {11},
  pages   = {3649--3658},
  year    = {2023},
  doi     = {10.2298/FIL2311649F},
}
\end{document}